# Ball rigidity and global stability from boundary chord means

**Omri Abas**
*Independent researcher, Kadima-Zoran, Israel*
omri.abas1@gmail.com · ORCID 0009-0003-4857-0790

17 December 2026

*In memory of my teacher, Amos Matalon*

**Abstract.** A ray starts at a boundary point of a convex body and travels in a direction sampled by the cosine law. For every $d \geq 2$ we prove that a convex body in $\mathbb{R}^d$ with $C^1$ boundary is a ball if the mean distance to the next hit is independent of the starting point. For $d = 3$ this means that a homogeneous body of this kind is a ball if its own gravity has constant normal component on the surface. The proof pairs reflected rays at a point where a containing ball touches the body. For $d \geq 3$ the result is stable: the boundary lies in a shell about the centroid whose thickness, relative to its outer radius, is at most a constant $C(d)$ times the oscillation of the mean divided by its boundary average. Ellipses rule out a linear estimate in the plane. We deduce, without assumptions on the boundary, that the points at which a random line, chosen by the motion-invariant measure, enters and leaves a convex body are independent only for balls in three dimensions. A three-dimensional convex body with $C^1$ boundary is close to a ball if, for every entry point, the exit point is nearly uniformly distributed. Finally, in equilibrium a particle reflected by the cosine law at the $C^1$ boundary of a convex body has uncorrelated successive flight lengths only in a ball.

**2020 Mathematics Subject Classification.** Primary 52A20. Secondary 31B20, 52A22, 52A40, 53C65, 60D05.

**Keywords.** Convex body, cosine law, mean chord length, Newtonian potential, ball rigidity, Hausdorff stability.

## 1. Introduction

In a ball of radius $R$, a ray that leaves the boundary at the angle $\gamma$ to the inward normal travels the distance $2R \cos \gamma$ before it meets the boundary again. In other convex bodies this distance also depends on the starting point. Suppose that at each boundary point we keep only one number, the mean distance when the direction is distributed by the cosine law. Can long and short chords compensate each other so exactly that this number is the same at every boundary point of a body that is not a ball?

The question arises in room acoustics, one step before a familiar formula. Under diffuse reflection the directions follow the cosine law at every point of the wall. If the mean distance to the next hit is averaged once more, uniformly over all starting points, the result in space is $4V/S$, where $V$ is the volume and $S$ the surface area. This is commonly called Cauchy's mean chord formula, and in acoustics its value is the mean free path [8, 12, 17]. The second average depends only on the ratio $V/S$. We show that the first average, taken point by point, still recognizes the ball.

To state this precisely, let $d \geq 2$, and let $K \subset \mathbb{R}^d$ be a convex body, that is, a compact convex set with nonempty interior. We assume that its boundary $\Sigma$ is of class $C^1$ and write $\nu_x$ for the outward unit normal at $x \in \Sigma$. If $v \in \mathbb{S}^{d-1}$ is a direction with $p = -\nu_x \cdot v > 0$, the ray from $x$ in the direction $v$ enters $K$, and we denote by $L_x(v)$ its length inside $K$. With the surface measure $d\omega$ on $\mathbb{S}^{d-1}$ we define

$$b_d = \int_{p>0} p \, d\omega, \qquad m(x) = \frac{1}{b_d} \int_{p>0} p \, L_x(v) \, d\omega(v).$$

The orthogonal projection of the inward hemisphere onto the hyperplane $\nu_x^\perp$ has Jacobian $p$. Hence $b_d$ is the volume of the unit ball in $\mathbb{R}^{d-1}$, for example $b_2 = 2$ and $b_3 = \pi$. We call $m(x)$ the reading at $x$.

***Theorem 1.*** *Let $d \geq 2$, and let $K \subset \mathbb{R}^d$ be a convex body with $C^1$ boundary. If $m$ is constant on the boundary, then $K$ is a ball.*

The converse is clear by symmetry. We shall also need the average of the readings, which is easy to compute. For a fixed direction $v$, the boundary points at which $v$ points inward project onto the shadow of $K$ in $v^\perp$, again with Jacobian $p$, and so the integral of $p \, L_x(v)$ over these points is the volume $V$. Integrating over $v$ and writing $\omega_d = |\mathbb{S}^{d-1}|$ we find

$$\ell := \frac{1}{S} \int_\Sigma m \, dS = \frac{\omega_d}{b_d} \frac{V}{S}, \tag{1}$$

which is $4V/S$ for $d = 3$.

Our second theorem concerns bodies whose readings are only nearly constant. Let $g$ be the centroid of $K$, let $r_g$ and $R_g$ be the smallest and the largest distance from $g$ to $\Sigma$, and put $\Delta = R_g - r_g$. The boundary thus lies in a shell of thickness $\Delta$ about $g$, and the ball with center $g$ and radius $½(r_g + R_g)$ has Hausdorff distance at most $½\Delta$ from $K$.

***Theorem 2.*** *For every $d \geq 3$ there is a constant $C(d)$ such that every convex body $K \subset \mathbb{R}^d$ with $C^1$ boundary satisfies*

$$\frac{\Delta}{R_g} \leq C(d) \, \frac{\operatorname{osc}_\Sigma m}{\ell}, \qquad \operatorname{osc}_\Sigma m = \max_\Sigma m - \min_\Sigma m. \tag{2}$$

*Let $C_*(\mu)$ be the best constant in the inequality $\Delta \leq C_*(\mu) \operatorname{osc}_\Sigma m$ for the bodies of this class with $V \geq \mu R_g^d$. Then $C_*(\mu) \asymp \mu^{-1}$ as $\mu \downarrow 0$. In the plane there is no estimate of the form (2), not even for bodies close to a disk.*

The proof of (2) is by contradiction and compactness, so it gives no value for $C(d)$. Perturbations of the ball by harmonics of degree two show that the power of $\mathrm{osc}_\Sigma\, m$ is optimal and that $C(d) \geq \frac{d+2}{d-2}$. To the best of our knowledge, both theorems are new, even for smooth bodies.

**Why the oscillation is divided by $\ell$.** The quotient $\mathrm{osc}_\Sigma\, m/R_g$ would not do in (2), because a body of small volume has small readings everywhere. Indeed, in polar coordinates about a boundary point $\int_{p>0} L_x^d \, d\omega = dV$, and Hölder's inequality gives $m(x)^d \leq c_d V$ with a constant $c_d$ that depends only on $d$. This is the classical bound for the attraction that a body of given volume can exert at a point [13, 18]. On the ellipsoids with semiaxes $(1, \ldots, 1, \epsilon)$ all readings therefore tend to zero with $\epsilon$, although $\Delta/R_g = 1 - \epsilon$. The second part of Theorem 2 measures the loss if one divides by $R_g$ after all. In Section 10 these ellipsoids also give $\liminf_{\mu \downarrow 0} \mu\, C_*(\mu) \geq b_d/d$.

**The field of the body.** In polar coordinates about $x$ the average over the rays becomes a component of a vector field. With

$$G(z) = \int_K \frac{z-y}{|z-y|^d}\, dy \qquad \text{we have} \qquad I(x) := \nu_x \cdot G(x) = b_d\, m(x). \tag{3}$$

For $d = 3$ the vector $-G(z)$ is, up to a physical constant, the gravitational attraction of the homogeneous body $K$ at the point $z$, and Theorem 1 characterizes the ball by the constant normal component of its own gravity on the surface. Theorem 2 bounds $\Delta/R_g$ by $C(3)$ times the oscillation of the normal component on $\Sigma$, divided by the absolute value of its average.

The normal component is what makes the problem hard. If instead the Newtonian potential of $K$ is constant on $\Sigma$, one can reflect a part of $K$ in a hyperplane and compare the contributions of the same volume element at two observation points. The nearer point receives the larger one, and so the difference has a sign. In (3) each distance comes together with a projection onto a normal that changes from point to point, and at the nearer point the projection may be the smaller one.

**The idea of the proof of Theorem 1.** We follow the radial component of the field along circular arcs that lie just outside the body and shrink to a point of contact, where a ball that contains $K$ touches $\Sigma$. In the limit the second derivative of this component is bounded above by the negative of an integral over $\Sigma$. The integrand changes sign, but two reflections show that the integral is positive unless the body is a ball. With the point of contact as the pole, the reflection in the equatorial hyperplane of the ball splits off a volume integral with a sign and leaves a boundary integral in which the normals still vary. For the latter we pair the rays from the pole by the reflection in a hyperplane that contains the normal at the pole. The end of each ray of a pair lies in the containing ball that touches $\Sigma$ at the end of the other. These inclusions remove the unknown normals and leave a comparison of the two lengths, which has a sign because the longer ray carries the smaller weight.

It remains to find a suitable point of contact. For a smooth body we would take a point and a tangent direction of least curvature. Since a $C^1$ boundary need not have a curvature, we start instead from circular arcs inside $K$ that follow the boundary closely. Section 2 first improves the regularity of the boundary, Section 3 finds a containing ball of fixed size at every boundary point, and Section 4 finds circular arcs of the same radius in $K$ whose midpoint is as close to $\Sigma$ as possible. Along these arcs, constancy of the readings forces the second difference of the radial component to be of smaller order than the square of the length, and by the two reflections this is impossible unless $K$ is a ball.

**From bodies near a ball to all bodies.** Near a ball, (2) follows from a linearization. This says nothing about very flat or very long bodies, and these are the critical ones, because by symmetry a slab and an infinite circular cylinder have constant readings. For $d = 3$ this is known in radiative heat transfer for the point mean beam length, whose limit for vanishing absorption is $m(x)$ [19]. We therefore consider sequences of bodies with average reading one whose readings become constant, and look at the place where the resemblance with the slab or the cylinder ends. If the bodies stay bounded in only one direction, they become flat, and at their edge the chords almost parallel to the two faces make the reading too large. If they stay bounded in at least two directions while others become unbounded, a limit at their end is the product of a linear space and a set with a single unbounded direction. Far from the end of this set, Theorem 1 in a lower dimension, which for $d = 3$ is the planar case, forces a round cross section, while at the end there is more surface than constant readings allow.

**Why the plane is different.** For stability the decisive quantity is the first variation of the readings at a ball. If the unit ball is perturbed to a body with radial function $1 + \epsilon Y$, where $Y$ is a spherical harmonic of degree $j \geq 1$, then the readings change to first order by

$$-\epsilon\, \frac{\omega_d}{b_d}\, \frac{(d-2)(j-1)}{d\,(2j+d-2)}\, Y. \tag{4}$$

The factor $j - 1$ vanishes for $j = 1$, because a translated ball has the same readings. The factor $d - 2$ vanishes in the plane. Along each fixed smooth radial perturbation of the disk, the first variation of the reading is therefore independent of the boundary point, and a linear estimate is impossible.

**Related results.** Bilyk and coauthors [4] show that among the bounded convex domains with $C^2$ boundary, in all dimensions, only the ball in $\mathbb{R}^3$ has the property that the two points at which a random line, chosen by the motion-invariant measure, meets the boundary are independent. Their proof lets the two points approach each other and reads off the curvature. They consider it very likely that the $C^2$ assumption can be relaxed, and Corollary 4 in Section 6 confirms this without any assumption on the boundary. Independence fixes the mean direction of the rays from a boundary point, so that the normal is continuous, and it fixes their mean length. Together the two facts force constant readings. By Corollary 8 in Section 9 a convex body in $\mathbb{R}^3$ with $C^1$ boundary is close to a ball if, for every entry point, the exit point is nearly uniformly distributed.

A reading keeps only the mean distance to the second endpoint, not its distribution. For planar bodies it appears as a conditional mean in Proposition 19 of Lotnikov [15]. Kloeckner and Kuperberg [13] determine the body for which the normal component of the field in (3) at one given point is largest. In our problem the body is fixed, and the point varies.

By a theorem of Fraenkel, stated as Theorem 1 in [16], a body whose Newtonian potential is constant on its boundary is a ball. The same conclusion holds if, for one radius smaller than the diameter, the intersections of the body with the balls of this radius about its boundary points all have the same volume [5]. In these problems the datum is an integral of a function of the distance, and in an inverse problem near a sphere studied by Günther [10] it is the gradient of the potential. For $d = 3$ the linear part of our problem at the ball is, up to a negative constant factor, the normal component of his linearization, because his field has the opposite sign. Our datum is only the normal component, so the change of the normal has to be estimated together with the change of the field.

Linear stability estimates are known for other boundary data. Ciraolo and Vezzoni [7] bound the thickness of a shell by the oscillation of the mean curvature, and Figalli and Zhang [9] use the $L^2$ norm of its deviation from a constant for sets close to a ball. In a planar Serrin problem, Li, Xie and Yang [14] also have to rule out long, thin convex domains before they can prove a linear estimate.

**Plan and notation.** Sections 2 to 6 prove Theorem 1, and Section 6 ends with Corollary 4 and a remark on successive flights. Sections 7 to 10 prove Theorem 2, and Section 9 ends with Corollary 8. We write $C$ and $c$ for positive constants that may change from one line to the next. In Sections 2 to 6 they may depend on $K$, but not on the points, segments or arcs under consideration. In Sections 7 and 10 they depend only on $d$, except in expansions along a fixed smooth perturbation, where they may also depend on the perturbation. In Section 8 they may also depend on the sets considered there.

## 2. Regularity of the boundary

In this section we assume that $I = \lambda$ is constant on $\Sigma$. The proof of Theorem 1 will lead to a surface integral whose convergence we can guarantee only if the normal is Hölder continuous with an exponent greater than ½. We obtain this regularity from the equation $I = \lambda$, read as a first-order equation for the height of the boundary over a tangent plane. Where $G$ is normal to $\Sigma$, this equation does not control the slope to first order, and so we work with second differences of the height. Convexity bounds them from one side, and the equation bounds them from the other. Note that $G$ is continuous, because its kernel is locally integrable, and that $\lambda$ is positive, because $I$ is an integral of positive lengths.

**An inequality for the slope.** In a local chart let $K$ lie below the graph of a concave $C^1$ function $u$, put $Z(X) = \big(X, u(X)\big)$, and write $G = (G', G_d)$ for the field at the point $Z(X)$. The normal there is $(-Du, 1)/\sqrt{1 + |Du|^2}$, so the equation $I = \lambda$ reads $G_d - Du \cdot G' = \lambda\sqrt{1 + |Du|^2}$. By the Cauchy-Schwarz inequality, every vector $q$ with $|q - G'| \le \lambda$ satisfies

$$Du(X) \cdot q \le \mathcal{L}(X, q) := G_d - \sqrt{\lambda^2 - |q - G'|^2},$$

and equality holds for $q = q_*(X) := G' + \lambda Du/\sqrt{1 + |Du|^2}$. We call the velocity of a curve $\gamma$ admissible if $|\dot{\gamma} - G'| \le \lambda$ along the curve. The height then grows at most at the rate $\mathcal{L}(\gamma, \dot{\gamma})$, and it grows exactly at this rate if $\dot{\gamma} = q_*(\gamma)$. This allows us to compare three curves with a common endpoint, as is usual for equations of Hamilton-Jacobi type [6].

In a smaller chart the slope of $u$ is bounded, so $|q_* - G'|$ stays below a number smaller than $\lambda$. Since $q_*$ is continuous, the equation $\dot{\gamma} = q_*(\gamma)$, $\gamma(0) = X$, has a solution on a time interval whose length does not depend on $X$. For a small vector $H$ we consider the curves $\gamma_{\pm}(t) = \gamma(t) \pm H(1 - t/T)$. They start at $X \pm H$ and meet $\gamma$ at the time $T$. Let $h = |H|$. If $h/T$ is small, the velocities of all three curves are admissible, because $G$ is uniformly continuous. We integrate the inequality along $\gamma_{\pm}$ and the equality along $\gamma$. The height at the common endpoint cancels, and we obtain

$$0 \le 2u(X) - u(X + H) - u(X - H) \le \int_0^T [\mathcal{L}(\gamma_+, \dot{\gamma}_+) + \mathcal{L}(\gamma_-, \dot{\gamma}_-) - 2\mathcal{L}(\gamma, \dot{\gamma})]\, dt. \tag{5}$$

**The first bound.** To estimate the right side of (5) we first replace the field at $Z(\gamma_{\pm})$ by the field at $Z(\gamma)$. The two velocity increments $\mp H/T$ are opposite, so their linear terms cancel, and the integral of what remains is $O(h^2/T)$. The replacement costs $O\big(Th \log(C/h)\big)$. To see this, take two points at distance $h$. The part of $K$ within distance $2h$ of them contributes $O(h)$ to either field, and on the rest the derivative of the kernel at distance $s$ is $O(s^{-d})$, which gives the logarithm after integration. For $T = h^{1/2}$ both costs together are at most $Ch^{3/2} \log(C/h)$.

Such a bound implies that $Du$ is Hölder continuous. Indeed, suppose that the second difference in (5) is at most $Ch^{1+\beta}$. It is the sum of the two numbers $u(X) \pm Du(X) \cdot H - u(X \pm H)$, which are nonnegative because $u$ is concave, and so each of them is at most $Ch^{1+\beta}$. For $|X - Y| = h$ and a unit vector $e$ we expand $u(Y)$ and $u(Y + he)$ about $X$, and $u(Y + he)$ also about $Y$. Subtracting these expansions we find $\big|\big(Du(X) - Du(Y)\big) \cdot e\big| \le C'h^{\beta}$. Hence $Du$ belongs to $C^{0,\beta}$ for every $\beta <$ ½, and we fix one such $\beta > 0$.

**Better bounds for the field.** The exponent ½ is not yet sufficient, but the new regularity improves the estimate of the field, and the same argument can be repeated. Fix $z = Z(X)$ and let $z_{\pm} = Z(X \pm H)$ with $h = |H|$. We claim that

$$|G(z') - G(z)| \le C|z' - z|, \qquad |G(z_+) + G(z_-) - 2G(z)| \le Ch^{1+\beta} \log(C/h) \tag{6}$$

for all points $z' \in \mathbb{R}^d$ near $z$. The first estimate will be used whenever we move off the boundary, and the second provides the cancellation that we need in (5).

To prove (6) we compare $K$ with the unit ball that touches $\Sigma$ at $z$ and has its center at $z - \nu_z$. At the displacement $w$ from its center the field of a unit ball is $\omega_d w/\big(d \max(1, |w|^d)\big)$, a Lipschitz function of $w$. The points $z_{\pm}$ have distance $O\big(h^{1+\beta}\big)$ from the unit sphere, so up to an error of this order the field there is the linear function $\omega_d w/d$. Since moreover $z_+ + z_- - 2z = O(h^{1+\beta})$, both estimates hold for the ball, and it remains to consider the difference of the two bodies. Both boundaries are tangent to the same plane at $z$, and so within distance $s$ of $z$ the difference is contained in a strip of thickness $Cs^{1+\beta}$ along this plane.

Let $h = |z' - z|$ in the first estimate and, as before, $h = |H|$ in the second. We begin with the part of the difference within distance $C_1 h$ of $z$, where $C_1$ is so large that the observation points have distance at most $½C_1 h$ from $z$. About each of the observation points we take the ball of radius $h^{1+\beta}$ and dyadic annuli outside it. The ball and, by the bound for the strip, each of the $O(\log(C/h))$ annuli contribute $O(h^{1+\beta})$, and the sum is within the bounds of (6). In an annulus of radius $s > C_1 h$ about $z$ the difference has volume $O(s^{d+\beta})$. A Taylor expansion of the kernel shows that it contributes $O(hs^{\beta})$ to the first estimate and $O(h^{1+\beta}s^{\beta} + h^2 s^{\beta-1})$ to the second one. The sums over dyadic values of $s$ are $O(h)$ and $O(h^{1+\beta})$, because $0 < \beta < 1$. This proves (6).

**The second bound.** We return to (5) and expand $\mathcal{L}$ jointly in the field and in the velocity. The linear terms in the velocity cancel as before. By (6) the linear terms in the field now contribute $O\left(Th^{1+\beta}\log(C/h)\right)$, and all quadratic terms together contribute $O(h^2/T)$. For $T = h^{(1-\beta)/2}$ the right side of (5) is at most $Ch^{(3+\beta)/2}\log(C/h)$. As before we conclude that $\Sigma$ is of class $C^{1,\alpha}$ for every $\alpha < ½(1+\beta)$, and we fix such an exponent with $\alpha > ½$.

## 3. A containing ball of fixed size

For distinct points $x, y \in \Sigma$ we define

$$k(x,y) = \frac{2\,\nu_x \cdot (x-y)}{|x-y|^2}, \qquad k_0 = \inf_{x \neq y} k(x,y).$$

This quotient is the two-point function that Andrews, Langford and McCoy [2] use for curvature flows, see also [1]. Expanding a square we see that, for $a > 0$, the inequality $k(x,y) \geq a$ holds if and only if $y$ lies in the ball of radius $1/a$ with center $x - \nu_x/a$, which touches $\Sigma$ at $x$. Thus $k_0 > 0$ means that at every boundary point the body is contained in a ball of radius $1/k_0$ that touches there. In this section we prove that $k_0 > 0$ if the readings are constant.

If $k_0 = 0$, there are segments in $K$ that run so close to the boundary that the depth of their midpoint is small compared with the square of their length. We shall find such segments whose endpoints lie on $\Sigma$ and have almost the same normal, so that the readings there can be compared with one fixed normal. For a fixed normal, however, the cosine-weighted mean length is a concave function of the observation point, and the rays that reach the far side of the body force its second differences along these segments to be at least of the order of the squared length. This will contradict constancy.

**Choosing the length.** To control the normals we need a bound not only for the depth but also for its derivative with respect to the length. The following observation provides both, here for segments and in Section 4 for arcs. Let $D$ be a nonnegative, nondecreasing function, and suppose that $D(t_j) \leq e_j t_j^2$ for some $t_j \downarrow 0$ and $e_j \to 0$. Then for every $j$ we can choose a point $t \in [½t_j, t_j]$ at which $D$ is differentiable, such that

$$D(t) \leq \epsilon t^2, \qquad 0 \leq D'(t) \leq \epsilon t, \qquad \epsilon = \epsilon_j \to 0. \tag{7}$$

Indeed, the integral of $D'$ over $[½t_j, t_j]$ is at most $D(t_j)$, so $D'(t) \leq 2e_j t_j \leq 4e_j t$ at some point $t$ of this interval, and $D(t) \leq e_j t_j^2 \leq 4e_j t^2$ by monotonicity. We take $\epsilon_j = 5e_j + 1/j$, so that $\epsilon_j > 0$.

**Segments close to the boundary.** Suppose that $k_0 = 0$. For small $t > 0$ let $D(t)$ be the smallest distance to $\Sigma$ that the midpoint of a segment of length $2t$ in $K$ can have. The minimum exists by compactness. Shortening a segment about its midpoint shows that $D$ is nondecreasing. To verify the hypothesis of (7), consider a chord $xy$ of length $2t$. The distance of its midpoint from the supporting plane at $x$ is $½\nu_x \cdot (x-y) = k(x,y)t^2$, and therefore $D(t) \leq k(x,y)t^2$. Since $k_0 = 0$, there are chords with $k(x,y) \to 0$. If their lengths tend to zero, the hypothesis holds. Otherwise a subsequence converges to a chord that lies in a supporting plane, hence in $\Sigma$, and $D$ vanishes near zero. In both cases we can choose $t$ and $\epsilon$ as in (7).

For such a $t$ let $x_\pm = z \pm tw$ with $|w| = 1$ be the endpoints of a minimizing segment, see Figure 1(a). Let $x \in \Sigma$ be a point nearest to the midpoint $z$, and let $n = \nu_x$. Then $z = x - Dn$, where $D = D(t)$ and, below, $D' = D'(t)$. Both endpoints lie below the supporting plane at $x$, so $|n \cdot w| \leq D/t$.

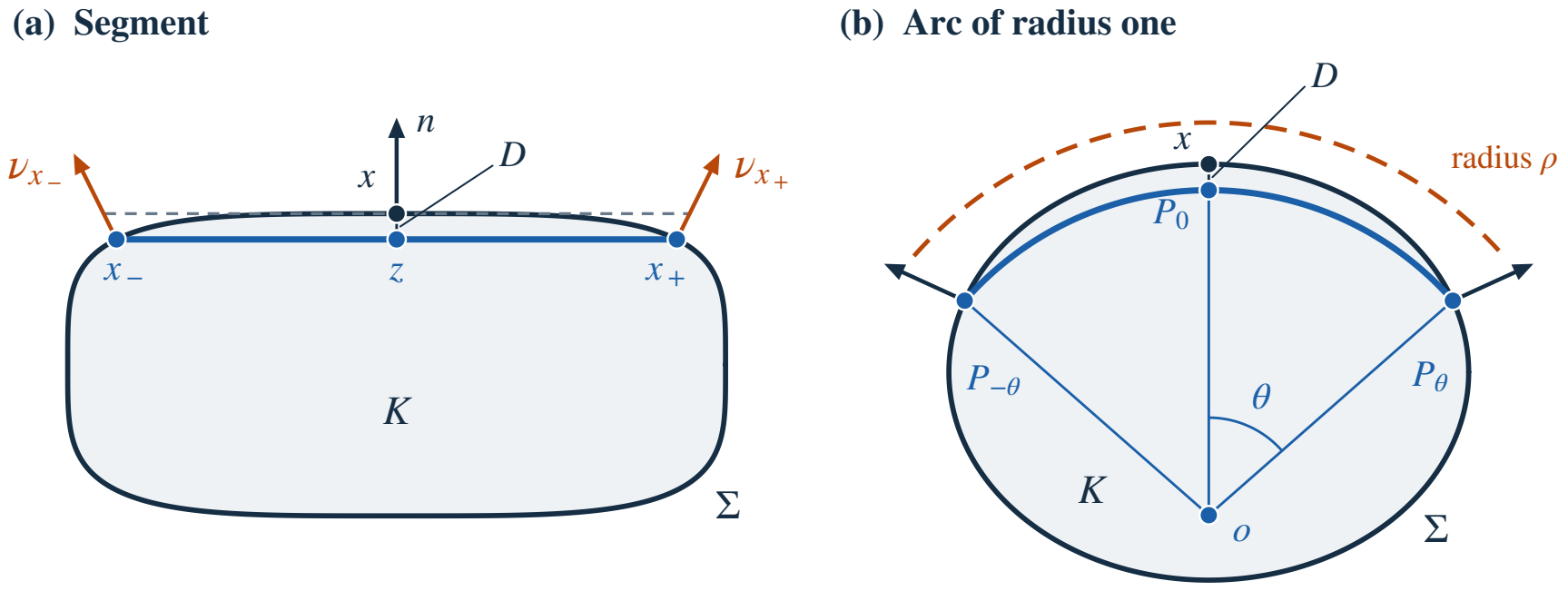

**Figure 1.** Segments and arcs close to the boundary. (a) The segment $x_-x_+$ has its ends on $\Sigma$, and its midpoint $z$ has the smallest possible distance $D$ from $\Sigma$. The normals at the ends are tilted away from the normal $n$ at the nearest point $x$, and the dashed line is the supporting plane at $x$. (b) The corresponding picture for an arc of radius one with the center $o$ and the ends $P_{\pm\theta}$, as in Section 4. The arrows are the normals at the ends. The dashed arc of radius $\rho$ carries the observation points outside $K$ that enter (10). The gap between the arcs of radius one and $\rho$ is exaggerated, and for the two bodies drawn here $D$ is large. In the proof $D/t^2$ and $D/\theta^2$ tend to zero.

We claim that $x_+$ and $x_-$ lie on $\Sigma$ and that $\nu_{x_\pm} = (n \pm D'w)/|n \pm D'w|$. For the proof we replace $x_+$ by a nearby point $y \in K$. The midpoint of the segment $yx_-$ has distance at least $D(½|y - x_-|)$ from $\Sigma$. On the other hand this distance is at most the distance of the midpoint from the supporting plane at $x$. The sum $D(½|y - x_-|) + ½n \cdot y$ is therefore bounded by a number that does not depend on $y$, and for $y = x_+$ it attains this bound. At $y = x_+$ the gradient of the sum is $½(n + D'w)$. It is not zero, because $D'$ is small. Hence $x_+$ is a boundary point, and the gradient is a positive multiple of the normal there. The other endpoint is treated in the same way.

**Comparison with a fixed normal.** To first order the normals at $x_+$ and $x_-$ differ from $n$ by opposite vectors. In the sum $I(x_+) + I(x_-)$ these vectors are multiplied by the difference $G(x_+) - G(x_-)$, which is $O(t)$ by (6). We may therefore replace both normals by $n$ at the cost of $O(tD' + (D')^2)$.

For $y \in K$ let $l(y, v)$ be the length of the ray from $y$ in the direction $v$ inside $K$, and let

$$J(y) = \int (-n \cdot v)_+ \, l(y, v) \, d\omega(v).$$

For fixed $v$ the function $l(\cdot, v)$ is concave, because $K$ contains all convex combinations of two of its segments. Hence $J$ is concave. In polar coordinates $n \cdot G(y)$ is the same integral with $-n \cdot v$ in place of its positive part, and so $n \cdot G(y) \leq J(y)$. At the midpoint $z$ the two quantities almost agree. If $n \cdot v > 0$, the ray from $z$ in the direction $v$ ends below the supporting plane at $x$, and this gives $(n \cdot v)\, l(z, v) \leq D$. Together with (6) we obtain $J(z) \leq n \cdot G(z) + O(D) \leq I(x) + O(D)$. Since $I$ is constant, we arrive at

$$0 \leq 2J(z) - J(x_+) - J(x_-) \leq O(D + tD' + (D')^2) = o(t^2). \tag{8}$$

**The far side of the body.** We now show that the middle term of (8) is at least a fixed multiple of $t^2$. For this we use the rays that end near a point of $\Sigma$ farthest from $x$, because the boundary cannot contain a segment around such a point. Pass to a subsequence along which $x$, $n$ and $w$ converge to $x_*$, $n_*$ and $w_*$, so that $w_* \perp n_*$. Let $y_*$ be a point of $K$ farthest from $x_*$, and let $v_*$ be the direction from $x_*$ to $y_*$. The ball about $x_*$ through $y_*$ contains $K$, and so $\nu_{y_*} = v_*$. We also have $n_* \cdot v_* < 0$. Otherwise $y_*$ would lie in the supporting plane at $x_*$, and $n_* \neq v_*$ would be a second normal at $y_*$. In particular $v_*$ is not parallel to $w_*$.

We take the midpoint $z$ as the origin and $w$ as the first coordinate axis. A direction near $v_*$ can be written as $v = (q + sw)/\sqrt{1 + s^2}$, where $q$ is a unit vector perpendicular to $w$. Since the normal $v_*$ at $y_*$ has a positive component along the limit of $q$, the far boundary in the plane spanned by $w$ and $q$ is near $y_*$ the graph of a concave function $b$ over the $w$-axis, with the height measured in the direction $q$. The ray from $z + \tau w$ in the direction $v$ meets this graph at a height $h = h(\tau, s)$. This height and the length of the ray are given by $h = b(X_\tau)$ with $X_\tau = \tau + sh$, and by $l = \sqrt{1 + s^2}\, h$.

For the limit ray through $y_*$ we have $b' = -s$ and $1 - sb' = 1 + s^2$. On a small cone of directions around $v_*$, for $|\tau| \leq t$ and late in the sequence, both $h$ and $1 - sb'$ are therefore bounded from above and from below by positive constants. Implicit differentiation gives

$$\partial_\tau X_\tau = \frac{1}{1 - sb'(X_\tau)}, \qquad \partial_\tau h = \frac{b'(X_\tau)}{1 - sb'(X_\tau)}, \qquad \frac{ds}{dX_0} = \frac{1 - sb'(X_0)}{b(X_0)}.$$

In the limit section through $y_*$ there is an interval $[A, B]$ of abscissas, strictly inside the range of the cone, with $b'(A) > b'(B)$. Otherwise the graph would be straight near $y_*$, and $y_*$ would be an interior point of a segment in $\Sigma$. This is impossible, because the point of a segment farthest from a given point is one of its ends. Since the sections converge together with their first derivatives, the drop $b'(A) - b'(B)$ stays above a fixed positive number for all $q$ near the limit and all late segments.

Let $0 < r \leq t$. By the first of the three formulas, $X_{-r}$ and $X_r$ lie on opposite sides of $X_0$, each at distance at least $cr$. The slope $b'$ decreases, and the function $a \mapsto a/(1 - sa)$ has a derivative that is bounded from below on the range in question. The second formula therefore gives

$$\partial_\tau h(-r, s) - \partial_\tau h(r, s) \geq c\,[b'(X_0 - cr) - b'(X_0 + cr)].$$

We integrate the bracket over $A \leq X_0 \leq B$. What remains are the integrals of $b'$ over two intervals of length $2cr$, centered at $A$ and at $B$, with opposite signs. By the uniform drop their difference is at least a fixed multiple of $r$, and the third formula turns this into a lower bound for the integral with respect to $s$. In the coordinates $(s, q)$ the measure on the sphere is $d\omega = (1 + s^2)^{-d/2}\, ds\, d\omega'(q)$, where $d\omega'$ is the surface measure of $\mathbb{S}^{d-2}$, that is, the counting measure on two points if $d = 2$. On the cone this density and the factor $-n \cdot v$ are bounded from below. The integral of $\partial_\tau h(-r, s) - \partial_\tau h(r, s)$ over $0 < r < t$ is $2h(0, s) - h(t, s) - h(-t, s)$. Hence the cone contributes at least $ct^2$ to the middle term of (8), and the other directions contribute nonnegative amounts because $l$ is concave. For small $t$ this contradicts (8), and so $k_0 > 0$.

## 4. Circular arcs close to the boundary

We scale $K$ so that $k_0 = 1$, and for $y \in \Sigma$ we put $c_y = y - \nu_y$. By Section 3, $K$ is contained in every unit ball with center $c_y$, and it is even the intersection of these balls, because each of them lies in the supporting half-space of $K$ at $y$. In particular $K$ is strictly convex. Since $k_0 = 1$, there are pairs of boundary points for which $k(x, y)$ is as close to one as we like. They will provide circular arcs of radius one whose midpoints, like those of the segments in the last section, have a distance from $\Sigma$ of smaller order than the square of the length.

**Arcs in $K$.** Let $o$ be a point, and let $e_1, e_d$ be orthonormal vectors. We put

$$n(\phi) = \sin \phi\, e_1 + \cos \phi\, e_d, \qquad P_\phi = o + n(\phi).$$

For small $\theta > 0$ the points $P_\phi$ with $|\phi| \le \theta$ form an arc of radius one with midpoint $P_0$. Let $D(\theta)$ be the smallest distance to $\Sigma$ that $P_0$ can have if the ends $P_{\pm\theta}$ belong to $K$, where $o$, $e_1$ and $e_d$ vary (Figure 1(b)).

If the two ends belong to $K$, then so does the whole arc. This is the spindle convexity of intersections of unit balls [3], and we include the short proof. Take the midpoint of the chord $P_{-\theta}P_\theta$ as the origin, and let $b$ be the center of a unit ball that contains $K$. The two ends lie in this ball, which means $|b|^2 + 2 \sin \theta\, |b \cdot e_1| \le \cos^2 \theta$. A point of the arc has the form $\sin \phi\, e_1 + u\, e_d$ with $|\phi| \le \theta$ and $u = \cos \phi - \cos \theta \ge 0$. The square of its distance from $b$ is at most

$$\sin^2 \phi + u^2 + \cos^2 \theta + 2u \cos \theta = 1.$$

So the point lies in every such ball, hence in $K$. It follows that a concentric arc with a smaller angle and the same midpoint is also admissible, and therefore $D$ is nondecreasing. The minimum exists by compactness.

**The hypothesis of (7).** Take $x, y \in \Sigma$ with $|x - y| = 2 \sin \theta$, where $\theta$ is small and $k = k(x, y)$ is close to one. We choose the arc with $P_\theta = x$ and $P_{-\theta} = y$ for which $e_d$ has the direction of the component of $\nu_x$ orthogonal to the chord. Since $\nu_x \cdot e_1 = k \sin \theta$, the height of $P_0$ above the center $x - \nu_x$, measured along $e_d$, is $1 - \cos \theta + \sqrt{1 - k^2 \sin^2 \theta}$. The distance of $P_0$ from $\Sigma$ is at most its distance from the unit sphere about $x - \nu_x$, and so

$$D(\theta) \le \cos \theta - \sqrt{1 - k^2 \sin^2 \theta} \le C(k - 1)\, \theta^2.$$

If there are pairs with $k(x, y) \to 1$ and $|x - y| \to 0$, this is the hypothesis of (7). Otherwise compactness yields two distinct points $x, y$ with $k(x, y) = 1$, which lie on the unit sphere about $c_x$. If $|x - y| < 2$, then by the spindle convexity shown above, which holds for $\theta < \pi/2$, the shorter arc between $x$ and $y$ on this sphere belongs to $K$, hence to $\Sigma$. The same is true for its subarcs, so $D$ vanishes near zero, and the hypothesis holds again. If $|x - y| = 2$, only one unit ball contains both points. All the balls with centers $c_y$ then coincide, and $K$ is a ball. From now on we exclude this case.

**The normals at the ends.** We choose $\theta$ and $\epsilon$ by (7) and consider a minimizing arc with $D = D(\theta)$ and $D' = D'(\theta)$. Let $x \in \Sigma$ be a point nearest to $P_0$ and $n = \nu_x$, so that $P_0 = x - Dn$. As for segments, we compare with other arcs. First we keep the ends fixed and rotate $e_d$ in the orthogonal complement of $e_1$. The midpoint of every competing arc has distance at least $D$ from $\Sigma$, and at most its distance from the supporting plane at $x$. Hence its scalar product with $n$ is at most $n \cdot P_0$. So among the unit vectors $e \perp e_1$ the product $n \cdot e$ is largest for $e = e_d$. The component of $n$ orthogonal to $e_1$ is therefore a multiple of $e_d$, and we can write $n = n(\zeta)$ with $|\zeta| \le \pi$. Both ends lie in the unit ball about $x - n$, which gives

$$2(1 - \cos \theta)[1 - (1 - D) \cos \zeta] \pm 2(1 - D) \sin \theta \sin \zeta \le 2D - D^2$$

for both signs. Adding the two inequalities we see that $\cos \zeta > 0$ if $\epsilon$ is small. Then the first term is nonnegative, and the two signs together show that $|\zeta| \le C\epsilon\theta$.

Next we move one end. The comparison also shows that $D(\theta) + n \cdot P_0$ is largest for our arc if $P_\theta$ varies in $K$ while $P_{-\theta}$ is fixed and the new $e_d$ is the normalized projection of the old one onto the orthogonal complement of the new chord. When $P_\theta$ moves with velocity $a$, the midpoint of the chord moves with velocity $½a$, the angle $\theta$ changes at the rate $a_1/(2 \cos \theta)$, and $e_d$ changes at the rate $-a_d e_1/(2 \sin \theta)$. The point $P_0$ lies at height $1 - \cos \theta$ above the midpoint. Since the components of $n$ are $\sin \zeta$ and $\cos \zeta$, we find that twice the gradient of the maximized quantity is

$$n + \frac{\cos \zeta \sin \theta + D'}{\cos \theta}\, e_1 - \sin \zeta \tan(\theta/2)\, e_d.$$

Since this vector is not zero, $P_\theta$ lies on $\Sigma$, and the vector has the direction of the normal there, which we write as $n(\phi_+)$. Comparing the components along $n'(\theta)$ and $n(\theta)$ we obtain

$$\tan(\phi_+ - \theta) = \frac{\cos \theta\, (\sin \zeta + D')}{\cos \zeta + \cos \theta \sin \zeta \tan(\theta/2) + D' \sin \theta}.$$

Since both $\zeta$ and $D'$ are $O(\epsilon\theta)$, the denominator is $1 + O(\epsilon\theta^2)$ and the numerator is $\zeta + D' + O(\epsilon\theta^3)$. Reversing $e_1$ we obtain the same for the other end. Altogether the normals at $P_{\pm\theta}$ are $n(\phi_\pm)$ with

$$\phi_\pm = \pm\theta + \zeta \pm D' + O(\epsilon\theta^3). \tag{9}$$

In particular the centers $c_y$ for $y = P_{\pm\theta}$ have distance $O(\epsilon\theta)$ from $o$.

**What constancy says along the arc.** We insert these normals into the identity $I(P_\theta) + I(P_{-\theta}) - 2I(x) = 0$. For $\rho \geq 1$ let

$$J_\rho(\phi) = n(\phi) \cdot G(o + \rho n(\phi)), \qquad S(\phi) = n'(\phi) \cdot G(P_\phi).$$

By (9), expanding the three normals gives

$$\begin{gathered} 0 = J_1(\theta) + J_1(-\theta) - 2J_1(0) \\ +\zeta\,[S(\theta) + S(-\theta) - 2S(0)] + D'\,[S(\theta) - S(-\theta)] + o(\theta^2). \end{gathered}$$

Here we have replaced $x$ by $P_0$, which costs $O(D)$ by (6). Both brackets are $O(\theta)$, again by (6), so the second line is $o(\theta^2)$.

To differentiate $J_\rho$ twice later on, we need observation points outside $K$, and so we move them outward by a small amount. Let $M > 0$ be a number that will be fixed in Section 6, and put $\kappa = M\epsilon\theta^2$ and $\rho = 1 + \kappa$. By (6) at the two ends and at $x$, this changes the three values of $J$ by $O(\kappa + D) = o(\theta^2)$. Hence

$$J_\rho(\theta) + J_\rho(-\theta) - 2J_\rho(0) = o(\theta^2). \tag{10}$$

## 5. Two reflections at a point of contact

If $K$ is not a ball, we shall show that $J_\rho''$ stays below a negative number along the arcs of the last section, which contradicts (10). In this section we consider the limit of the arcs for $\theta \to 0$, in which the observation point has reached the boundary. The negative of the second derivative is then, at least formally, an integral over $\Sigma$ whose integrand changes sign. Two reflections show that this integral is nevertheless positive.

**The limit frame and the kernel.** The points $o$ stay bounded, so a subsequence of the frames $(o, e_1, e_d)$ converges. Since $D$ and $\zeta$ tend to zero, the point $P_0$ lies on $\Sigma$ in the limit and has the normal $e_d$. We take the limit of $o$ as the origin. Then $e_d \in \Sigma$ and $\nu_{e_d} = e_d$, and $K$ lies in the unit ball about the origin. For every $y \in \Sigma$ the unit ball with center $c = c_y$ contains $e_d$, and this means

$$2c_d \geq |c|^2. \tag{11}$$

For an observation point $\rho e_d$ the radial component of the field is the integral over $K$ of the kernel $F_\rho = (\rho - y_d)/r^d$, where $r = |\rho e_d - y|$. We regard $F_\rho$ as a function of $y_d$ and $b = |y|^2$ and denote derivatives with respect to $y_d$ for fixed $b$ by primes. This is convenient because a rotation about the origin changes $y_d$ but not $b$. With $A = \rho(\rho - y_d)$ one finds

$$F_\rho{}' = \frac{dA - r^2}{r^{d+2}}, \qquad F_\rho{}'' = d\rho\,\frac{(d+2)A - 2r^2}{r^{d+4}}. \tag{12}$$

For $\rho \geq 1$ and $|y| \leq \rho$, $y \neq \rho e_d$, both derivatives are nonnegative, because $A \geq 0$ and $2A - r^2 = \rho^2 - b \geq 0$, and they are positive if $|y| < \rho$.

***Lemma 3.*** *Let $K$ be a convex body whose boundary $\Sigma$ is of class $C^{1,\alpha}$ with $\alpha > ½$, and suppose that $K$ lies in the closed unit ball with center $c_y = y - \nu_y$ for every $y \in \Sigma$. Let $e_d \in \Sigma$ with $\nu_{e_d} = e_d$, let $e_1$ be a unit vector orthogonal to $e_d$, and put $\xi = y_d e_1 - y_1 e_d$. Then the integral*

$$\mathcal{J} = \int_\Sigma y_1\, F_1{}'(y_d, |y|^2)\, \xi \cdot \nu_y \, dS_y$$

*converges absolutely. It is positive unless $K$ is the unit ball.*

**Proof.** Near the pole $e_d$ let $l = |y - e_d|$. The tangent plane at the pole is horizontal, so $1 - y_d = O(l^{1+\alpha})$, and consequently $F_1{}' = O(l^{\alpha-d-1})$ and $\xi \cdot \nu_y = O(l^\alpha)$. The surface element is comparable to $l^{d-2}\, dl\, d\omega'$. Together with the factor $y_1$ we obtain the bound $O(l^{2\alpha-2})\, dl$. The dimension has canceled, and the integral converges because $\alpha > ½$.

**First reflection.** Let $\sigma$ be the reflection in the hyperplane $y_d = 0$, and let $K_\pm = K \cap \{\pm y_d > 0\}$. Since $c_d \geq 0$ for all centers, reflecting a point of the lower half upward does not increase its distance from any center. As at the beginning of Section 4, the hypothesis implies that $K$ is the intersection of the unit balls about these centers and that $K$ is strictly convex. Hence $\sigma K_- \subset K_+$, see Figure 2(a). We apply the divergence theorem to the field $y_1 F_1{}'(-y_d, b)\, \xi$, once on $K_+$ and once on $\sigma K_-$, and subtract. On the upper side this field is smooth, because its singularity is at $-e_d$. The integrals over the faces in the hyperplane $y_d = 0$ cancel. If the hyperplane does not meet the interior of $K$, they vanish, because by strict convexity it contains at most one point of $K$. Since $\xi(\sigma y) = -\sigma\xi(y)$, the integral over the remaining boundary of $\sigma K_-$ is the negative of the contribution of the lower half of $\Sigma$ to $\mathcal{J}$. With $D_+ = K_+ \setminus \sigma K_-$ we arrive at

$$\begin{aligned} \mathcal{J} = {} & \int_{\Sigma \cap \{y_d > 0\}} y_1\, [F_1{}'(y_d, b) - F_1{}'(-y_d, b)]\, \xi \cdot \nu_y \, dS_y \\ & + \int_{D_+} [y_1^2 F_1{}''(-y_d, b) + y_d F_1{}'(-y_d, b)]\, dy. \end{aligned} \tag{13}$$

By (12) the volume integrand in (13) is strictly positive wherever $y_d > 0$ and $|y| < 1$. The second integral is thus positive unless $D_+$ has volume zero. In that case $K_+$ and $\sigma K_-$ have the same closure, and $K$ is symmetric with respect to the hyperplane $y_d = 0$. Together with every center $c$ the point $\sigma c$ is then a center as well, so that (11) for both gives $c = 0$, and $K$ is the unit ball. It remains to show that the first integral in (13) is never negative.

**A monotone quantity.** We describe the upper part of $\Sigma$ by the rays from the pole. For $y = e_d + lv$ let $p = -v_d > 0$. Then $y_d = 1 - lp$ and $b = 1 - l(2p - l)$, and $l \leq 2p$ because $K$ lies in the unit ball. Let $B(l)$ be the bracket in the first integral of (13) if $lp < 1$, and let $B(l) = 0$ if $lp \geq 1$. With this convention we may use rays that leave $K$ below the equatorial plane as partners of rays that leave it above. We claim that

$$H(l) = (1 - lp)\, l^{d+1} B(l)$$

is nonnegative and nonincreasing for $0 < l \leq 2p$, so that in the pairs below the longer ray carries the smaller weight. It suffices to consider $lp < 1$. The bracket $B(l)$ is the integral of $F_1''(\cdot, b)$ from $-y_d$ to $y_d$ with $b \leq 1$, so it is nonnegative by (12). For the monotonicity we write $dA - r^2 = (2A - r^2) + (d - 2)A$. The first term is $1 - b$ and does not change under the reflection $\sigma$, while $A$ changes from $lp$ to $2 - lp$. The squared distance from the pole changes from $l^2$ to $s^2 = 4 - 4lp + l^2$. This gives

$$l^{d+1} B(l) = (2p - l) \left[ 1 - \left( \frac{l}{s} \right)^{d+2} \right] + (d - 2) \left[ p - \frac{l^{d+1}(2 - lp)}{s^{d+2}} \right].$$

We have $s \geq l$, and $s$ does not increase with $l$, since $(s^2)' = 2l - 4p \leq 0$. The first product therefore consists of two nonnegative factors that do not increase. In the second bracket, which appears only for $d \geq 3$, the numerator $l^{d+1}(2 - lp)$ has the derivative $l^d[2(d + 1) - (d + 2)lp] > 0$, so the fraction increases. The sum is thus nonincreasing, and since it is also nonnegative, multiplication by the decreasing factor $1 - lp$ preserves the monotonicity. Since $H(l)$ tends to zero as $lp \to 1$, the claim follows.

**Second reflection.** Let $Pv$ be the direction that is obtained from $v$ by reversing the first component. The rays from the pole in the directions $v$ and $Pv$ leave $K$ at two points. We call them $Y$ and $Z$ in such a way that $Y = e_d + Lv$ and $Z = e_d + L'Pv$ with $L \geq L'$. By strict convexity $\beta = \nu_Y \cdot v$ and $\beta' = \nu_Z \cdot Pv$ are positive. Besides (11), all that we use about the normals $\nu_Y$ and $\nu_Z$ is that each of the two exits lies in the unit ball that touches $\Sigma$ at the other one, see Figure 2(b). In formulas,

$$\Gamma_Y := \nu_Y \cdot (Y - Z) - ½|Y - Z|^2 \geq 0, \qquad \Gamma_Z := \nu_Z \cdot (Z - Y) - ½|Y - Z|^2 \geq 0.$$

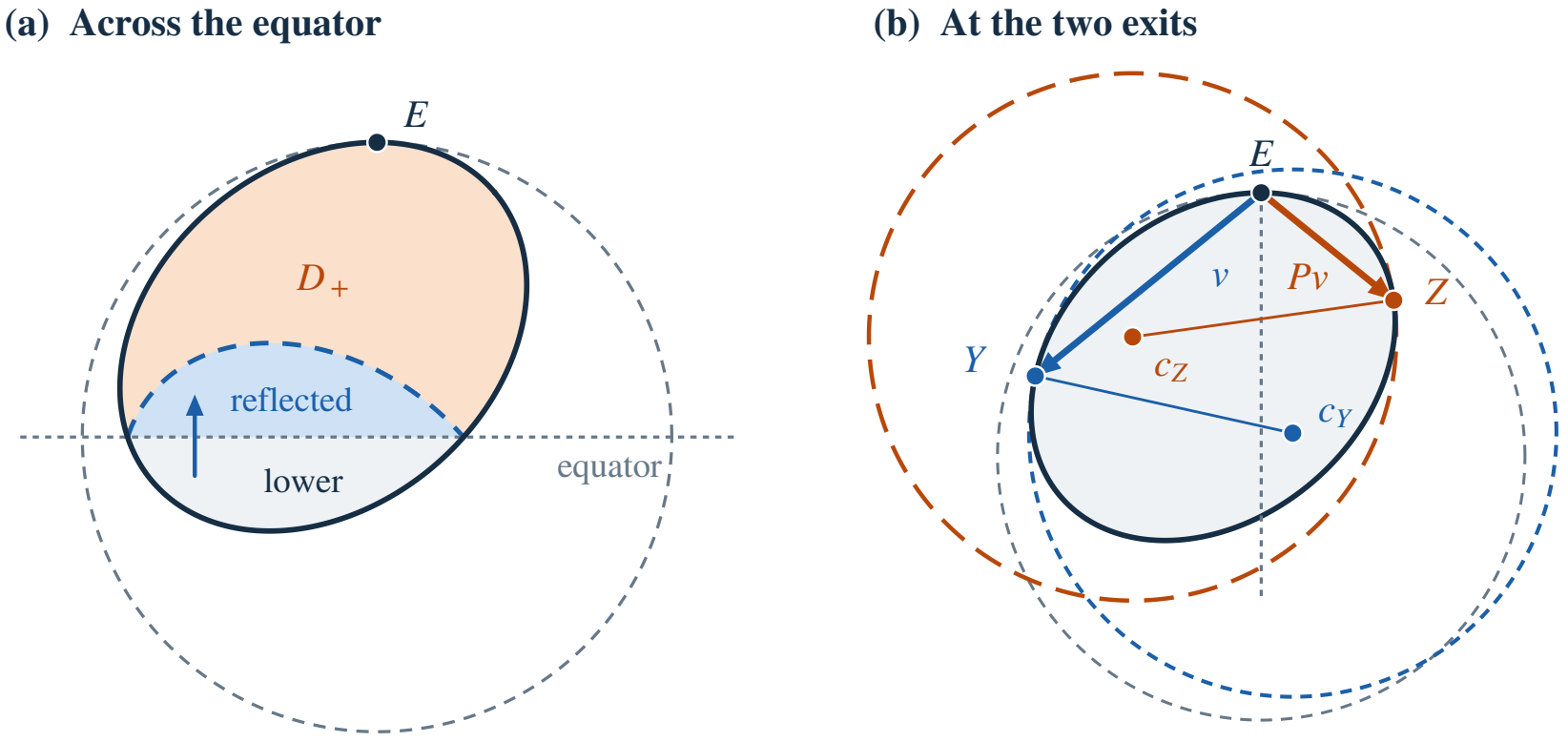

**Figure 2.** The two reflections, shown for an ellipse with the contact point $E = e_d$. The thin dashed circle through $E$ bounds the unit ball that touches there. (a) The reflected lower part of $K$ lies inside the upper part and leaves the region $D_+$ uncovered. (b) The reflection in the vertical dashed line exchanges the directions $v$ and $Pv$, but the two rays have different lengths. The unit ball with the center $c_Y$, which touches at $Y$ (short dashes), contains $Z$, and the one with the center $c_Z$, which touches at $Z$ (long dashes), contains $Y$.

These two inequalities control the first coordinates of the centers $c_Y$ and $c_Z$, whose signs we do not know. Let $\delta = L - L'$. We insert $Y - Z = \delta v + 2L'v_1 e_1 = \delta Pv + 2Lv_1 e_1$ and $|Y - Z|^2 = \delta^2 + 4LL'v_1^2$ and obtain

$$2L'v_1\, c_{Y,1} = \delta\beta - ½\delta^2 - \Gamma_Y, \qquad 2Lv_1\, c_{Z,1} = \delta\beta' + ½\delta^2 + \Gamma_Z.$$

Since $\nu_y = y - c_y$, we have $\xi \cdot \nu_y = y_1 c_d - y_d c_1$, and the surface element at $Y$ is $L^{d-1} d\omega/\beta$. Per unit solid angle the exit $Y$ thus contributes $v_1^2 L^{d+1} B(L) c_{Y,d}/\beta - v_1 H(L) c_{Y,1}/(L\beta)$ to the first integral in (13). The contribution of $Z$ has the same form with $-v_1$ in place of $v_1$. Adding the two and eliminating $c_{Y,1}$ and $c_{Z,1}$ we find

$$\begin{aligned} &\frac{\delta\,[H(L') - H(L)]}{2LL'} + v_1^2 \left[ \frac{L^{d+1} B(L)\, c_{Y,d}}{\beta} + \frac{L'^{\,d+1} B(L')\, c_{Z,d}}{\beta'} \right] \\ &\quad + \frac{1}{2LL'} \left[ \frac{H(L) \left( \frac{1}{2}\delta^2 + \Gamma_Y \right)}{\beta} + \frac{H(L') \left( \frac{1}{2}\delta^2 + \Gamma_Z \right)}{\beta'} \right]. \end{aligned} \tag{14}$$

The first term of (14) is nonnegative because $L \geq L'$ and $H$ does not increase. The second is nonnegative by (11), and the third because $H$, $\Gamma_Y$ and $\Gamma_Z$ are nonnegative. Since the reflection $P$ preserves the solid angle, we may integrate over pairs, and so the first integral in (13) is nonnegative. □

## 6. Passage to the point of contact

To complete the proof of Theorem 1, suppose that the readings are constant and that $K$ is not a ball, and consider the subsequence of frames from the last section. By Lemma 3 the integral $\mathcal{J}$ in the limit frame is positive, and we want to conclude that $-J_\rho''$ stays above a positive number along all sufficiently late arcs. Away from the observation point this is a question of continuity. Near it the kernel becomes singular in the limit, but there it is enough to show that a small cap of $\Sigma$ cannot contribute much with the wrong sign.

**The second derivative.** Let $|\phi| \le \theta$. We take $o$ as the origin and use the moving axes $e_d = n(\phi)$ and $e_1 = n'(\phi)$. In these coordinates the point $P_\phi$ is $e_d$. It belongs to $K$, because the whole arc does, and so (11) holds for all centers $c = c_y$ also in the moving frame. If $\rho e_d$ lies outside $K$, we can differentiate under the integral sign. Since $n'' = -n$, the second derivative of $F_\rho(y \cdot n(\phi), |y|^2)$ is $y_1^2 F_\rho{}'' - y_d F_\rho{}'$, and this equals $-\mathrm{div}\left(y_1 F_\rho{}' \xi\right)$, because $\xi$ is the velocity field of a rotation. Hence

$$-J_\rho{}''(\phi) = \int_\Sigma y_1 \, F_\rho{}'(y_d, |y|^2) \, (y_1 c_d - y_d c_1) \, dS_y. \tag{15}$$

This is the integral of Lemma 3 with the observation point moved out of the body, but in the moving frame $K$ may protrude a little from the unit sphere near $e_d$, where $F_\rho{}'$ may be negative.

**The top of the body.** Near $e_d$ the boundary is a graph $y = \left(Y, u(Y)\right)$ over a horizontal disk. We write $l = |Y|$ and choose $h > 0$ so small that for $l < h$ and all late arcs we have $\nu_d \ge ½$ and $u \ge ½$, with $C^{1,\alpha}$ bounds for $u$ that depend neither on the arc nor on $\phi$. Let $u(0) = 1 + f$. Then $f \ge 0$, because $e_d \in K$. We need a bound for $f$, to see that the observation point lies outside $K$, and a bound for the slope $\partial_1 u(0)$.

Let $P$ be the end of the arc that is nearer to $e_d$, at the angle $\theta - |\phi|$ from it. By Section 4 the center $c_P$ of the unit ball touching at $P$ is $O(\epsilon\theta)$. The top point $(1 + f)e_d$ lies in this ball and $P$ on its boundary, so $|(1 + f)e_d - c_P| \le |P - c_P|$. Taking squares we get

$$2f\left(1 - c_{P,d}\right) + f^2 \le 2(e_d - P) \cdot c_P \le C\epsilon\theta \, (\theta - |\phi|).$$

The factor $\theta - |\phi|$ is essential, because we shall divide by it to bound the slope. Let $c$ be the center of the ball that touches at the top point. From $|(1 + f)e_d - c| = 1$ and $c_d \ge 0$ we get $c_d - ½|c|^2 \le f + ½f^2$. Both ends of the arc lie in this ball, and therefore

$$c_1 \sin(\pm\theta - \phi) \ge ½|c|^2 - c_d \cos(\pm\theta - \phi) \ge -f - ½f^2.$$

If $|\phi| < \theta$, the two sines have opposite signs, and their size is at least a fixed multiple of $\theta - |\phi|$. Dividing by them we obtain $|c_1| \le C\epsilon\theta$. For $\phi = \pm\theta$ this was proved in Section 4. The normal at the top point is $(1 + f)e_d - c$, and so $|\partial_1 u(0)| \le C\epsilon\theta$.

**The choice of $M$.** Let $x$ be the point of $\Sigma$ nearest to $P_0$, as in Section 4. Relative to $o$, the unit ball touching there has the center $n(0) - (1 - D)n(\zeta)$. In the moving frame the horizontal component of this center is $O(\epsilon\theta)$, and its height is $O(\epsilon\theta^2)$. Since $K$ lies in this ball, we have $|y|^2 \le 1 + C\epsilon(\theta^2 + l^2)$ for the points of the cap $l < h$.

None of the constants so far depends on $M$, so we can now fix $M$ larger than twice the constants in the bounds for $f$ and $|y|^2$. For $\kappa = M\epsilon\theta^2$ we then have $f \le ½\kappa$, so $\rho e_d$ lies outside $K$, and

$$2A - r^2 = \rho^2 - |y|^2 \ge \kappa - C\epsilon l^2, \qquad r \asymp l + \kappa.$$

The second relation follows from $r \ge l$ and $\kappa/2 \le |\rho - u(Y)| + Cl$. Adding $r^2 \ge l^2$ in the first relation we see that $A \ge 0$ for small $\epsilon$. We write again $dA - r^2 = (2A - r^2) + (d - 2)A$ and conclude that the negative part of the kernel satisfies

$$\left(F_\rho{}'\right)_- \le \frac{C\epsilon l^2}{r^{d+2}}. \tag{16}$$

**The contribution of the cap.** It remains to see how much the cap can subtract from (15). We reflect the first coordinate of $Y$ and mark the quantities at the reflected point of the graph by a tilde. We thus compare the balls that touch $\Sigma$ at two points with the same horizontal distance from the pole, and this will control the sign of the difference $c_1 - \tilde{c}_1$ up to a small error. Let

$$Q = \epsilon\theta + l^\alpha, \qquad w = \frac{uF_\rho{}'}{\nu_d}, \qquad \delta u = u - \tilde{u}.$$

On the segment between $Y$ and its reflection $|\partial_1 u| \le CQ$. Hence $|\delta u| \le ClQ$ and $|c_1| + |\tilde{c}_1| \le CQ$, and by Hölder continuity $|c - \tilde{c}| + |\nu - \tilde{\nu}| \le Cl^\alpha$. Since $|A| \le Cr$, formula (12) shows that $F_\rho{}'$ is bounded by $Cr^{-d-1}$, and its total derivative with respect to the height, for fixed $Y$, by $Cr^{-d-2}$. All heights between $u$ and $\tilde{u}$ have distance comparable to $l + \kappa$ from the observation point. Consequently

$$|w| \le \frac{C}{(l + \kappa)^{d+1}}, \qquad |w - \tilde{w}| \le C\left(\frac{lQ}{(l + \kappa)^{d+2}} + \frac{l^\alpha}{(l + \kappa)^{d+1}}\right).$$

In (15) the part with $y_1^2 c_d$ is nonnegative where $F_\rho{}' \ge 0$, and where $F_\rho{}' < 0$ the cap contributes at least $-C\epsilon h$ by (16). In the part with $-y_1 y_d c_1$ we combine each point $y$ of the graph with $y_1 > 0$ and its reflected point $\tilde{y}$. Per unit of horizontal area they give together

$$-½y_1(c_1 - \tilde{c}_1)(w + \tilde{w}) - ½y_1(c_1 + \tilde{c}_1)(w - \tilde{w}). \tag{17}$$

For the first term of (17) we use once more that each of two boundary points lies in the ball that touches at the other one. Adding $|y - \tilde{c}|^2 \le |y - c|^2$ and $|\tilde{y} - c|^2 \le |\tilde{y} - \tilde{c}|^2$ we obtain $(y - \tilde{y}) \cdot (c - \tilde{c}) \le 0$, which means

$$-y_1(c_1 - \tilde{c}_1) \ge ½ \, \delta u \, (c_d - \tilde{c}_d) \ge -C \, l^{1+\alpha} Q.$$

Where $w + \tilde{w}$ is positive, the first term of (17) is thus at least $-Cl^{1+\alpha}Q/(l + \kappa)^{d+1}$. Where it is negative, we use $|c - \tilde{c}| \le Cl^\alpha$ and (16). With the area factor $l^{d-2}$ the possible loss there is at most $C\epsilon \, l^{\alpha-1} \, dl$, and its integral tends to zero with $\epsilon$. For the second term of (17) we insert the bounds for $c_1 + \tilde{c}_1$ and $w - \widetilde{w}$. Altogether the remaining loss of the cap is at most a constant times

$$\int_0^h \frac{l^d Q^2}{(l+\kappa)^{d+2}}\, dl + \int_0^h \frac{l^{d-1+\alpha} Q}{(l+\kappa)^{d+1}}\, dl \leq C\left(\frac{(\epsilon\theta)^2}{\kappa} + h^{2\alpha-1} + h^{\alpha-1/2}\right).$$

Here we have used $Q^2 \leq 2(\epsilon\theta)^2 + 2l^{2\alpha}$ in the first integral and $Q \leq C\sqrt{l+\kappa}$ in the second, which holds because $\epsilon\theta = \sqrt{\epsilon\kappa/M}$ and $\alpha > 1/2$. Since $(\epsilon\theta)^2/\kappa = \epsilon/M$ tends to zero, the upper limit of the loss of the cap along the sequence is at most $C(h^{2\alpha-1} + h^{\alpha-1/2})$, which is small if $h$ is small.

**Conclusion.** Choose any $\phi_j$ with $|\phi_j| \leq \theta_j$ along the sequence of arcs. Outside the cap the integrands in (15) are bounded, and because the moving frames converge to the limit frame, they converge to the integrand of $\mathcal{J}$ except on the edge of the limit cap, which has measure zero. The constants in the bound for the cap and the number $M$ remain valid if $h$ is made smaller. We may therefore first let $j \to \infty$ for fixed $h$ and then let $h \to 0$. Since $\mathcal{J}$ converges absolutely, we obtain

$$\liminf_{j\to\infty}\left[-J_{\rho_j}{}''(\phi_j)\right] \geq \mathcal{J} > 0.$$

Hence there is a number $\delta_0 > 0$ with $J_\rho{}'' \leq -\delta_0$ on every sufficiently late arc. Integrating $J_\rho{}''(\phi)$ against $\theta - |\phi|$ we see that the left side of (10) is at most $-\delta_0\theta^2$. This contradicts (10), and Theorem 1 is proved.

**Independent endpoints.** We now consider random lines. The directed lines in $\mathbb{R}^d$ carry a measure that is invariant under rigid motions and unique up to a factor, namely $d\omega(v)$ for the direction $v$ times the Lebesgue measure on $v^\perp$. We normalize it to a probability measure on the lines that meet a convex body $K$. Let $\boldsymbol{X}$ and $\boldsymbol{Y}$ be the points at which a random line enters and leaves $K$. For the ball in $\mathbb{R}^3$ these two points are independent, see [4] and the references given there.

***Corollary 4.*** *Let $d \geq 2$, and let $K \subset \mathbb{R}^d$ be a convex body. If $\boldsymbol{X}$ and $\boldsymbol{Y}$ are independent, then $d = 3$ and $K$ is a ball.*

**Proof.** The outward unit normal $\nu_x$ exists at almost every point $x$ of $\Sigma = \partial K$. The projection of $\Sigma$ along $v$ to $v^\perp$ has Jacobian $p = -\nu_x \cdot v$ at the points of entrance. Hence the entrance point $x$ and the direction $v$ have the joint density $p/(b_d S)$ with respect to $dS_x\, d\omega(v)$ on the set $p > 0$. So $\boldsymbol{X}$ is uniformly distributed on $\Sigma$, and given $\boldsymbol{X} = x$ the direction has the density $p/b_d$, as in the definition of $m$. Reversing the lines we see that $\boldsymbol{Y}$ is uniformly distributed as well.

Suppose that $\boldsymbol{X}$ and $\boldsymbol{Y}$ are independent. Then for every measurable function $\varphi$ that is bounded on bounded sets, and for almost every $x \in \Sigma$, the mean of $\varphi(\boldsymbol{Y} - x)$ given $\boldsymbol{X} = x$ is equal to the mean of $\varphi(y - x)$ over $y \in \Sigma$. We use this for two functions. For $\varphi(z) = z/|z|$, $\varphi(0) = 0$, the conditional mean is the mean direction of the rays from $x$. By symmetry about the normal it is $-\gamma_d \nu_x$ with the positive number $\gamma_d = b_d^{-1} \int_{p>0} p^2\, d\omega$. To express the other mean we define

$$\Phi(z) = \frac{1}{S}\int_\Sigma |z - y|\, dS_y.$$

This function is of class $C^1$ on $\mathbb{R}^d$, because its gradient, the mean over $y \in \Sigma$ of the unit vectors $(z - y)/|z - y|$, is continuous. At $z = x$ the gradient is minus the mean of $\varphi(y - x)$, and therefore

$$\nabla\Phi(x) = \gamma_d\, \nu_x \qquad \text{for almost every } x \in \Sigma.$$

Near any boundary point, with a suitable vertical axis, $\Sigma$ is the graph of a Lipschitz function $u$ on a ball, and $K$ lies below it. The function $U \mapsto \Phi(U, u(U))$ is Lipschitz as well. By the last identity its gradient vanishes almost everywhere, and so it is constant. Moreover, if $N$ is a Lipschitz constant of $u$, then $\partial_d \Phi = \gamma_d \nu_d \geq \gamma_d (1 + N^2)^{-1/2}$ almost everywhere on the graph, and hence everywhere by continuity. By the implicit function theorem $\Sigma$ is of class $C^1$. Since $\Sigma$ is connected, $\Phi$ is constant on $\Sigma$.

Now that $\Sigma$ is of class $C^1$, the reading $m$ is defined everywhere, and by (3) it is continuous. For the second function, $\varphi(z) = |z|$, the conditional mean is $m(x)$ and the other mean is $\Phi(x)$. Hence $m = \Phi$ almost everywhere on $\Sigma$, and by continuity everywhere. So $m$ is constant, and $K$ is a ball by Theorem 1.

It remains to find the dimension, and we may assume that $K$ is the unit ball. The line through two points $x$ and $y$ of the unit sphere makes the same angle with the normals at both points, and the cosine of this angle is $|x - y|/2$. Since $d\omega(v) = |x - y|^{1-d}(\nu_y \cdot v)\, dS_y$ for $v = (y - x)/|y - x|$, given $\boldsymbol{X} = x$ the point $\boldsymbol{Y}$ has the density $|x - y|^{3-d}/(4b_d)$ with respect to $dS_y$. Since $\boldsymbol{Y}$ is independent of $\boldsymbol{X}$, this density is constant, and $d = 3$. □

**Successive flights.** The readings also govern a particle that moves in $K$ along straight lines and leaves each point of reflection in a new direction, chosen by the cosine law independently of its past. If the first point of reflection is uniformly distributed on $\Sigma$, two successive points have the joint distribution of the points $\boldsymbol{X}$ and $\boldsymbol{Y}$ above. This distribution is symmetric, so the chain of these points is stationary and reversible [8]. Let $L_-$ be the length of the flight from $\boldsymbol{X}$ to $\boldsymbol{Y}$ and $L_+$ the length of the next flight, which begins at $\boldsymbol{Y}$. Given $\boldsymbol{Y}$ they are independent, and by symmetry both have the conditional mean $m(\boldsymbol{Y})$. Hence

$$\text{Cov}(L_-, L_+) = \frac{1}{S}\int_\Sigma (m - \ell)^2\, dS$$

for every convex body, where $m$ is defined almost everywhere on $\Sigma$. By Theorem 1 the lengths of two successive flights in a convex body with $C^1$ boundary are therefore uncorrelated if and only if the body is a ball. In a statistical theory of reverberation, Hanyu [11] neglects such covariances as an approximation, but finds positive correlations by ray tracing with diffuse reflection in three rectangular rooms.

For the stationary chain the covariance is positive in every convex polytope, and more generally whenever $\Sigma$ contains a flat face $F$ of dimension $d-1$. To see this, let $z$ be the midpoint of two distinct points $x_{\pm}$ in the relative interior of $F$. There is an extreme point $w$ of $K$ outside the hyperplane of $F$, and the ray from $z$ through $w$ ends at $w$. In a fixed direction the length of the ray is a concave function of its starting point, as in Section 3. If equality held at the midpoint $z$ in the direction of $w-z$, then $w$ would be the midpoint of the ends of the two parallel rays from $x_{\pm}$. These ends are distinct, which is impossible for an extreme point. The strict inequality persists for nearby directions, and so $2m(z) > m(x_+) + m(x_-)$. By (3) the reading is continuous in the relative interior of $F$, so it is not constant almost everywhere.

## 7. A linear estimate near the ball

We now ask what nearly constant readings imply, first for bodies close to a ball.

***Proposition 5.*** *Let $d \geq 3$. There are positive numbers $\eta_0$ and $C_0$, depending only on $d$, such that every convex body $K \subset \mathbb{R}^d$ with $C^1$ boundary and $\Delta \leq \eta_0 R_g$ satisfies $\Delta \leq C_0 \, osc_\Sigma \, m$.*

The proof linearizes the readings at the ball. Translations do not change the readings, and we remove them by placing the centroid at the origin. The main difficulty is that a convex body in a shell of relative thickness $\eta$ can have normals tilted by an angle of order $\sqrt{\eta}$. The square of this angle is of the same order as the linear term that we want to see. We therefore look only at the two points where the linear term is largest and smallest, because there the tilt is much smaller, at most of order $\eta|\log \eta|$.

**Proof.** We may assume that $g = 0$, $R_g = 1$ and $0 < \eta = \Delta \leq ½$. Put $r = 1 - \eta$ and $\Lambda = 1 + |\log \eta|$. Since $K$ contains the ball of radius $r$ about the origin, the rays from the origin cross $\Sigma$ transversally, and $\Sigma$ is the set of points $\rho(u)u$, $u \in \mathbb{S}^{d-1}$, with a $C^1$ function $\rho = r + \eta f$ such that $\min f = 0$ and $\max f = 1$.

**The tilt of the normal.** At $x = ae \in \Sigma$ with $|e| = 1$ we write $\nu_x = pe + n_T$ with $n_T \perp e$. The supporting plane at $x$ has distance $ap$ from the origin, and $ap \geq r$. Since $a \leq 1$, this gives $0 \leq 1 - p \leq \eta$ and $|n_T|^2 = 1 - p^2 \leq 2\eta$. The gradient of $\rho$ at $e$ is $-an_T/p$. With $t = |u - e|$ we therefore have

$$|\rho(u) - \rho(e)| \leq C \min\left(\eta, \sqrt{\eta}\, t\right) \qquad (u \in \mathbb{S}^{d-1}). \tag{18}$$

The measure on the sphere satisfies $d\omega = t^{d-2}(1 - ¼t^2)^{(d-3)/2}\, dt\, d\omega' \leq t^{d-2}\, dt\, d\omega'$ for $d \geq 3$, so all integrals below reduce to integrals over $0 < t < 2$.

**The operator.** For continuous functions $f$ on the sphere we define

$$Tf(e) = \frac{1}{\omega_d} \int_{\mathbb{S}^{d-1}} \frac{f(u)}{|e-u|^{d-2}}\, d\omega(u), \qquad \mathcal{A} = \frac{d-2}{d}\, \mathrm{Id} - T.$$

The generating function of the Gegenbauer polynomials and the addition formula show that $T$ multiplies spherical harmonics of degree $j$ by $\frac{d-2}{2j+d-2}$. In particular $T1 = 1$, and $\mathcal{A}$ multiplies them by

$$\frac{2(d-2)(j-1)}{d\,(2j+d-2)}. \tag{19}$$

For the function $f$ of our body, $Tf$ is of class $C^1$ and satisfies $|\nabla Tf| \leq C\Lambda$. The first statement holds because $T$ commutes with rotations and $f$ is of class $C^1$. An integration by parts then shows that the derivative of $Tf$ is the principal value of the integral with the differentiated kernel. Let $\zeta$ be a unit tangent vector at $e$. The derivative of the kernel in the direction $\zeta$ is at most $Ct^{1-d}$, and it changes sign under the reflection $u \mapsto u'$ in the hyperplane orthogonal to $\zeta$. By (18) we have $|f(u) - f(u')| \leq C \min\left(1, t/\sqrt{\eta}\right)$. Integrating over pairs of mirror images we find $|\nabla Tf| \leq C \int_0^2 \min\left(1, t/\sqrt{\eta}\right) t^{-1} dt \leq C\Lambda$.

**The field.** The ball of radius $a$ about the origin contributes $\omega_d a/d$ to the component of $G(x)$ along $e$, and nothing to the orthogonal component. The rest of $G(x)$ is the integral of $s^{d-1}(ae - su)/|ae - su|^d$ over $u \in \mathbb{S}^{d-1}$ and over $s$ from $a$ to $\rho(u)$. Here

$$|ae - su|^2 = (a-s)^2 + as\, t^2, \qquad e \cdot (ae - su) = ½st^2 + (a - s).$$

By (18) we have $(a-s)^2 \leq C\eta t^2$ between the two radii, and therefore $|ae - su|^{-d} = (as)^{-d/2} t^{-d}\left(1 + O(\eta)\right)$. The term $½st^2$ thus contributes $½t^{2-d}\left(\rho(u) - a\right)\left(1 + O(\eta)\right)$ after integration over $s$, and $½\omega_d \eta\, (Tf - f)(e) + O(\eta^2)$ after integration over $u$. The contribution of the term $a - s$ is at most $C \int_0^2 \min\left(\eta, \sqrt{\eta}\, t\right)^2 t^{-2} dt = O\left(\eta^{3/2}\right)$.

The part of $ae - su$ orthogonal to $e$ has length at most $st$. The component $W$ of $G(x)$ orthogonal to $e$ therefore satisfies $|W| \leq C \int_0^2 \min\left(\eta, \sqrt{\eta}\, t\right) t^{-1} dt \leq C\eta\Lambda$. Since $\omega_d a/d = \omega_d\left(r + \eta f(e)\right)/d$, projecting $G(x)$ on $\nu_x = pe + n_T$ gives

$$I(x) = \frac{\omega_d r}{d} - \frac{\omega_d \eta}{2}\, \mathcal{A}f(e) - \frac{\omega_d a}{d}(1 - p) + n_T \cdot W + O\left(\eta^{3/2}\right). \tag{20}$$

**The extremal points.** The second term of (20) is the linear term that we are looking for, and the next two terms contain the tilt, where in general $1 - p$ can be of order $\eta$. But at a point $e$ where $\mathcal{A}f$ has a maximum or a minimum the gradient of $\mathcal{A}f$ vanishes, and so $\nabla f = \frac{d}{d-2} \nabla Tf = O(\Lambda)$. There $|n_T| \leq C\eta\Lambda$ and $1 - p \leq |n_T|^2$, so that both tilt terms are $O(\eta^2 \Lambda^2)$. Comparing the readings at these two points we obtain

$$\mathrm{osc}_\Sigma\, I \geq ½\omega_d\, \eta\, \mathrm{osc}\, \mathcal{A}f - C\eta^{3/2}. \tag{21}$$

**Inverting the linear term.** It remains to bound $\operatorname{osc} \mathcal{A}f$ from below. Let $X$ be the space of continuous functions on the sphere that are orthogonal to the constants and to the coordinate functions. The operator $\frac{d}{d-2}\mathcal{A} = \mathrm{Id} - \frac{d}{d-2}T$ maps $X$ into itself, and by (19) it is injective there. Since $T$ is compact on continuous functions, the Fredholm alternative shows that $\mathcal{A}$ has a bounded inverse on $X$. Since a function with mean zero is bounded by its oscillation, $\operatorname{osc} q \leq C \operatorname{osc} \mathcal{A}q$ for all $q \in X$.

The function $f$ need not belong to $X$, but up to a constant it is close to a function that does. Since the centroid is at the origin, $\int \rho^{d+1} u \, d\omega(u) = 0$, and expanding in $\eta$ we get $\left|\int f u \, d\omega(u)\right| \leq C\eta$. Let $q \in X$ be the function that remains when we subtract from $f$ its components of degree zero and one. Then $\operatorname{osc} q \geq 1 - C\eta$. Since $\mathcal{A}$ maps constants to constants and annihilates the coordinate functions, $\operatorname{osc} \mathcal{A}q = \operatorname{osc} \mathcal{A}f$. With (21) we conclude that $b_d \operatorname{osc}_\Sigma m \geq c\,\eta - C\eta^{3/2}$. This proves the proposition if $\eta_0$ is small enough. □

**The exponent and the constant.** For smooth perturbations the errors are smaller. Let $Y$ be a smooth nonconstant function on the sphere. For small $\epsilon > 0$ the body with radial function $1 + \epsilon Y$ is convex. After division by $1 + \epsilon \max Y$ its radial function is $r + \eta f$ with the fixed function $f = (Y - \min Y)/\operatorname{osc} Y$ and with $\eta = \epsilon \operatorname{osc} Y/(1 + \epsilon \max Y)$. The derivation of (20) applies to it, because the position of the centroid was not used there. Now $|\rho(u) - \rho(e)| \leq C\eta t$ and $|n_T| \leq C\eta$ with a constant that depends on $f$. So $W = O(\eta)$, the contribution of the term $a - s$ is $O(\eta^2)$, and all terms of (20) after the second are $O(\eta^2)$. This proves formula (4) for the first variation. If $Y$ is a spherical harmonic of degree two, the bodies are symmetric about the origin, and $\Delta = \epsilon \operatorname{osc} Y$. Since $\ell/R_g$ tends to $\omega_d/(d\,b_d)$, the quotient of $\operatorname{osc}_\Sigma m/\ell$ and $\Delta/R_g$ tends to $\frac{d-2}{d+2}$. Hence no power of $\operatorname{osc}_\Sigma m/\ell$ greater than one can stand on the right side of (2), and $C(d) \geq \frac{d+2}{d-2}$.

**The plane.** For smooth $f$ the expansion holds for $d = 2$ as well, because the factor $(1 - ¼t^2)^{-1/2}$ that then appears in $d\omega$ is integrable. The kernel $|e - u|^{2-d}$ is constant, so $Tf$ is the mean value of $f$, and $\mathcal{A}f = -Tf$ is a constant function. For each fixed smooth function $f$ the readings on $\Sigma$ are therefore constant up to $O(\eta^2)$, where the implied constant depends on $f$. If $f$ is not constant and has no component of degree one, the centroid moves only by $O(\eta^2)$, and $\Delta$ is of order $\eta$. So there is no estimate of the form (2) in the plane, not even near the disk.

## 8. Limits of bodies and half-infinite bodies

The proof of (2) for all bodies uses limits of bodies whose readings become constant. Such a limit may be unbounded, but the next lemma shows that it has no corners if the readings converge to a positive constant.

We say that closed convex sets $H_j$ converge locally to a closed convex set $H$ if their distance functions converge to that of $H$ uniformly on compact sets. Every sequence of closed convex sets that meet a fixed ball has a locally convergent subsequence. For an unbounded set $H$ the field $G_H$ is defined by the same integral as in (3), whenever it converges absolutely. This is the case if $H$ is contained in a set $\mathbb{R}^k \times \{|Y| \leq C\} \subset \mathbb{R}^k \times \mathbb{R}^{d-k}$ with $k \leq d - 2$, because the part beyond distance $A$ then contributes at most $C \int_A^\infty s^{1-d} s^{k-1} \, ds = C' A^{k+1-d}$.

***Lemma 6.*** *Let $H_j \subset \mathbb{R}^d$ be closed convex sets with interior and with $C^1$ boundary, all contained in a fixed ball or all contained in a fixed set $\mathbb{R}^k \times \{|Y| \leq C\}$ with $k \leq d - 2$. Suppose that they converge locally to a closed convex set $H$ with interior, and that $\nu \cdot G_{H_j}$ tends to a constant $\lambda > 0$ uniformly on bounded parts of $\partial H_j$. Then $\partial H$ is of class $C^1$, and $\nu \cdot G_H = \lambda$ on $\partial H$.*

**Proof.** Let $N$ be the outward unit normal of a supporting plane of $H$ at a point $x \in \partial H$. We first find points of $\partial H_j$ with almost the same normal. The point of $H$ nearest to $x + N$ is $x$, at distance one. If $x_j$ denotes the point of $H_j$ nearest to $x + N$, local convergence shows that $x_j \to x$ and that the distances converge to one. So for large $j$ the point $x_j$ lies on $\partial H_j$, and its normal $(x + N - x_j)/|x + N - x_j|$ converges to $N$.

Next we show that $G_{H_j}(x_j) \to G_H(x)$. The parts of the integrals within distance $h$ of the observation point are at most $\omega_d h$, and the parts beyond a large distance $A$ are small as well. In between the kernels converge uniformly, and the indicator functions of $H_j$ converge to that of $H$ outside the null set $\partial H$. We conclude that $N \cdot G_H(x) = \lambda$ for every such $N$.

Suppose that there were two different outward unit normals $N_1, N_2$ of supporting planes at $x$. Since $H$ has interior, they are not opposite, and $(N_1 + N_2)/|N_1 + N_2|$ is also the outward normal of a supporting plane at $x$. Its scalar product with $G_H(x)$ is $2\lambda/|N_1 + N_2| > \lambda$, a contradiction. The normal is therefore unique at every boundary point, and a convex set with this property has a $C^1$ boundary. □

The second lemma excludes constant readings for half-infinite sets, such as a half-infinite cylinder with a cap.

***Lemma 7.*** *Let $n \geq 3$. Let $F \subset [0, \infty) \times \mathbb{R}^{n-1}$ be a closed convex set with interior that is contained in $\mathbb{R} \times \{|Y| \leq C\}$ for some $C$ and satisfies $F + se_1 \subset F$ for all $s \geq 0$. Then $F$ does not have a $C^1$ boundary on which $\nu \cdot G_F$ is a positive constant.*

**Proof.** Here $G_F$ is the field in $\mathbb{R}^n$, with the kernel $(z - y)/|z - y|^n$. Suppose that $\partial F$ is $C^1$ and $\nu \cdot G_F = \lambda > 0$.

**The shape far from the end.** The sections $D_s = \{Y: (s, Y) \in F\}$ increase with $s$. Let $D$ be the closure of their union. As $s \to \infty$, the sets $F - se_1$ converge locally to the cylinder $Z = \mathbb{R} \times D$, which by Lemma 6 has a $C^1$ boundary with $\nu \cdot G_Z = \lambda$. Since $\int_{\mathbb{R}} (\tau^2 + |Y|^2)^{-n/2} \, d\tau$ is a constant multiple of $|Y|^{1-n}$, integration along the axis shows that the readings of $D$, as a convex body in $\mathbb{R}^{n-1}$, are constant. By Theorem 1 in dimension $n - 1 \geq 2$, $D$ is a ball. We move its center to the origin and call its radius $r$.

**The flux of the field.** The flux of $(z - y)/|z - y|^n$ through the boundary of a bounded convex set is $\omega_n$ if $y$ is an interior point and zero if $y$ lies outside the closure, while the points $y$ on the boundary form a null set. Integrating over $y$ we see that the flux of $G_F$ or $G_Z$ through the boundary of a bounded convex subset of $F$ or $Z$ is $\omega_n$ times its volume. The order of integration can be changed, because $\int_Z |z-y|^{1-n}\,dy$ is bounded uniformly in $z$.

We apply this to a piece of $Z$ of length one. By symmetry the component of $G_Z$ along the axis vanishes on the two flat faces. Hence $\lambda$ times the surface area of $D$ is $\omega_n$ times its volume, and since $D$ is a ball of radius $r$ in $\mathbb{R}^{n-1}$,

$$\frac{\omega_n}{\lambda} = \frac{n-1}{r}. \tag{22}$$

Now let $F_s = F \cap \{x_1 < s\}$ and $\Sigma_s = \partial F \cap \{x_1 < s\}$. The flux of $G_F$ through the boundary of $F_s$ gives

$$\lambda\,|\Sigma_s| + \int_{D_s} e_1 \cdot G_F(s,Y)\,dY = \omega_n |F_s|. \tag{23}$$

The integral over $D_s$ tends to zero as $s \to \infty$. To see this, recall that $e_1 \cdot G_Z = 0$ at the points $(s,Y)$, $Y \in D_s$. The absolute value of $e_1 \cdot G_F(s,Y)$ is therefore at most the integral of $|(s,Y)-y|^{1-n}$ over $Z \setminus F$. The part of $Z \setminus F$ within distance $A$ of the section has volume at most $2A\,|D \setminus D_{s-A}|$, which tends to zero as $s \to \infty$. Over a set $E$ the integral of $|x-y|^{1-n}$ is at most $C|E|^{1/n}$, so for fixed $A$ this part tends to zero. The remaining part contributes at most $CA^{2-n}$, and we let first $s$ and then $A$ tend to infinity.

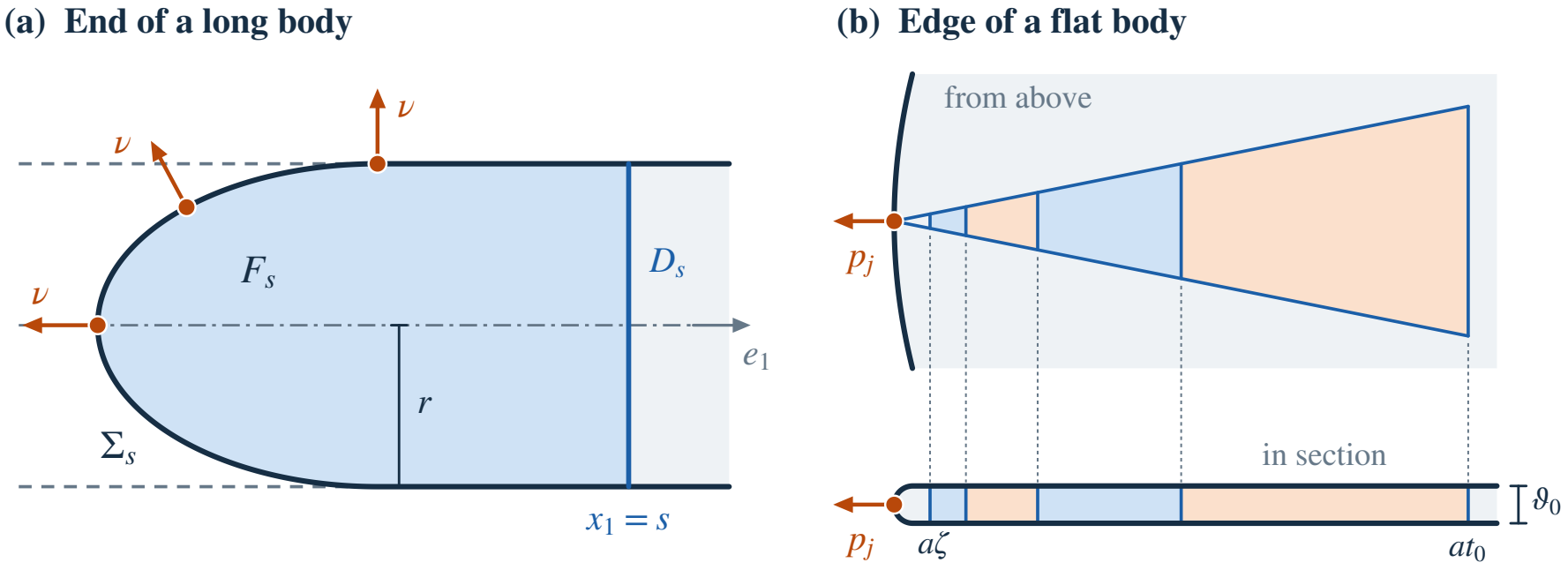

**Figure 3.** Where the resemblance with a cylinder or a slab ends. (a) The end of a long body, as in Lemma 7. On the cylindrical part $(0,Y) \cdot \nu = r$, but near the end the normals turn toward $-e_1$, and the area $|\Sigma_s|$ is larger than $(n-1)|F_s|/r$. (b) The edge of a flat body, seen from above and in section, as in Section 9. The depths of the strips double from one to the next between $a\zeta$ and $at_0$. For fixed $\zeta > 0$ the thickness converges uniformly to $\vartheta_0$ on the indicated strips as $j \to \infty$, so every strip contributes about the same amount to the reading at $p_j$.

**Too much surface.** The vector field $(0,Y)/r$ has divergence $(n-1)/r$. It is parallel to the section $x_1 = s$, and its length is at most one on $Z$. By the divergence theorem

$$|\Sigma_s| - \frac{n-1}{r}|F_s| = \int_{\Sigma_s} \left(1 - \frac{(0,Y)\cdot \nu}{r}\right) dS. \tag{24}$$

By (22) and (23) the left side of (24) tends to zero as $s \to \infty$. The integrand on the right is nonnegative, so the right side does not decrease with $s$. It must therefore be zero for every $s$, which means that $(0,Y) \cdot \nu = r$ on all of $\partial F$. But at a point of $F$ where $x_1$ is smallest the normal is $-e_1$, and there $(0,Y) \cdot \nu = 0$, see Figure 3(a). This contradiction proves the lemma. □

## 9. Proof of the estimate for all bodies

Suppose that (2) fails in some dimension $d \geq 3$. Then there are convex bodies $K_j$ with $C^1$ boundary such that $\Delta_j/R_j > j \operatorname{osc} m_j/\ell_j$, where $R_j$ is the outer radius $R_g$ of $K_j$. Since $\Delta_j \leq R_j$ and $\ell_j$ is an average of $m_j$, the quotient $m_j/\ell_j$ tends to one uniformly on $\partial K_j$. No chord of $K_j$ is longer than $2R_j$, so $\ell_j \leq 2R_j$, and by Proposition 5 the quotient $\Delta_j/R_j$ cannot tend to zero along a subsequence. We scale the bodies so that $\ell_j = 1$. Then $I_j = \nu \cdot G_{K_j}$ tends to the constant $\lambda = b_d$, uniformly on $\partial K_j$. Here constants may depend on the sequence, but not on $j$, and we pass to subsequences as needed.

**The scales of a body.** We measure the size of $K_j$ in $d$ orthogonal directions. Let $a_1$ be the diameter of $K_j$, and choose coordinates such that it is attained from $0$ to $a_1 e_1$. If $e_1, \ldots, e_i$ are chosen, let $a_{i+1}$ be the greatest distance of a point of $K_j$ from the space spanned by them, and let $e_{i+1}$ be the direction from this space to such a point. Then $a_1 \geq a_2 \geq \cdots \geq a_d > 0$, and $K_j$ is contained in the box $\prod[-a_i, a_i]$. It also contains a simplex with one vertex at the origin whose other vertices are the rows of a triangular matrix with the diagonal $a_1, \ldots, a_d$. Volume and surface area of convex bodies are monotone under inclusion, and the surface area is at least twice the area of the projection to the first $d-1$ coordinates. Hence the volume of $K_j$ is comparable to $a_1 \cdots a_d$ and its surface area to $a_1 \cdots a_{d-1}$. By (1) the average $\ell_j = 1$ is comparable to their quotient $a_d$, so $a_d$ is bounded from above and from below.

**Bounded diameter.** Suppose that $a_1$ stays bounded. Since $a_d$ is bounded from below, the bodies then converge, after translations, to a convex body. By Lemma 6 it has a $C^1$ boundary and constant readings, and by Theorem 1 it is a ball. The centroids converge as well, so $\Delta_j/R_j \to 0$, which was excluded.

**Unbounded diameter.** Otherwise we may assume that each $a_i$ either stays bounded or tends to infinity. Let $k$ be the largest index for which $a_k \to \infty$. Since $a_d$ is bounded, $1 \leq k \leq d-1$. We write points as $(X,Y) \in \mathbb{R}^k \times \mathbb{R}^{d-k}$, so that $|Y| \leq C$ on $K_j$, and denote the projection of $K_j$ to $\mathbb{R}^k$ by $P_j$. If we divide the $i$th coordinate by $a_i$, the projections lie in a fixed cube and have volume at least $1/k!$, so they contain balls of fixed radius. Hence the inradius of $P_j$ is at least $ca_k$ and tends to infinity.

**First case:** $k \le d-2$**.** For $d = 3$ this is the case of long bodies, and we look at $K_j$ near a suitable boundary point. A largest ball in $P_j$ touches $\partial P_j$ at some point $q_j$, and we choose a point $p_j \in K_j$ over $q_j$. Since the tangent plane of the ball at $q_j$ supports $P_j$, the normal of $K_j$ at $p_j$ lies in $\mathbb{R}^k \times \{0\}$ and is equal to the normal of the ball at $q_j$. We move $p_j$ to the origin and apply an orthogonal map of $\mathbb{R}^k$ that takes this normal to $-e_1$. Let $F$ be a local limit of the moved bodies. It is contained in $\{X_1 \ge 0,\ |Y| \le C\}$. As the radii of the balls tend to infinity and $Y$ stays bounded, $F$ has a point over each $X$ with $X_1 > 0$.

To apply Lemma 6 we first show that $F$ has interior. In the moved coordinates $I_j(p_j)$ is the integral of $X_1|(X,Y)|^{-d}$ over $K_j$. This function is integrable over the whole set $\{X_1 > 0,\ |Y| \le C\}$, because for $k \le d-2$ its integral over $X$ is a constant multiple of $|Y|^{k+1-d}$, which is integrable near zero in $\mathbb{R}^{d-k}$. We may therefore apply Fatou's lemma to the difference of this majorant and the integrands, and obtain $\lambda \le \int_F X_1\,|(X,Y)|^{-d}\,dX\,dY$. So $F$ has interior, and by Lemma 6 its boundary is $C^1$ with $\nu \cdot G_F = \lambda$.

Next we split off the lines contained in $F$. If $X_1 > 0$, then for every $s > 0$ there is a point $(sX, Y_s) \in F$ with $|Y_s| \le C$. For $z \in F$, $\tau \ge 0$ and $s > \tau$ the points $\left(1 - \frac{\tau}{s}\right)z + \frac{\tau}{s}(sX, Y_s)$ of $F$ converge to $z + \tau(X, 0)$ as $s \to \infty$, so $(X, 0)$ belongs to the recession cone of $F$. This cone is closed, so it contains $(X, 0)$ whenever $X_1 \ge 0$. Hence $F = \mathbb{R}^{k-1} \times F'$, where $F' \subset [0, \infty) \times \mathbb{R}^{d-k}$ contains with each point the ray in the direction $e_1$. Integration over $\mathbb{R}^{k-1}$ turns the kernel $(x-y)/|x-y|^d$ into a constant multiple of the corresponding kernel in dimension $n = d-k+1 \ge 3$. Thus $F'$ has a $C^1$ boundary on which $\nu \cdot G_{F'}$ is a positive constant, which is impossible by Lemma 7.

**Second case:** $k = d-1$**.** For these flat bodies the field of the limit set is no longer given by an absolutely convergent integral, and we argue directly. We first show that the thickness is constant away from the edge, and then that the reading at the edge is too large. Divide the first $d-1$ coordinates by $a_1, \ldots, a_{d-1}$ and leave the last one unchanged. The bodies so obtained converge to a convex body $H$. Let $\hat{P}_j$ and $P$ be the projections of the rescaled bodies and of $H$ to $\mathbb{R}^{d-1}$, and let $\vartheta(U)$ be the length of the vertical fiber of $H$ over $U \in P^\circ$. Over $\hat{P}_j$ each rescaled body lies between the graphs of a convex and a concave function. These functions are bounded, so for large $j$ they have a common Lipschitz constant on each compact subset of $P^\circ$, and since the bodies converge to $H$, the functions converge uniformly there to those that bound $H$.

We now return to the original coordinates. There the fiber of the $j$th rescaled body over $U$ becomes the fiber of $K_j$ over the point $A_jU$, where $A_j = \mathrm{diag}(a_1, \ldots, a_{d-1})$. We move the upper endpoint of this fiber to the origin. A bounded horizontal displacement changes the rescaled coordinates only by $O(1/a_{d-1})$, and the slopes are now of this order as well. The moved bodies therefore converge locally to the slab $-\vartheta(U) \le x_d \le 0$, and their normals at the origin tend to $e_d$. The ray from the origin in the direction $v$, $v_d < 0$, has the length $\vartheta(U)/|v_d|$ in this slab, and each point between its ends belongs to the moved bodies for large $j$. By Fatou's lemma

$$\lambda \ge \int_{v_d<0} |v_d|\,\frac{\vartheta(U)}{|v_d|}\,d\omega(v) = \frac{\omega_d}{2}\,\vartheta(U).$$

On the other hand $\lambda = b_d\ell_j = \omega_d V_j/S_j$, and $S_j$ is at least twice the area of $P_j$. In the limit $\lambda$ is therefore at most $½\omega_d$ times the mean value of $\vartheta$ over $P$. Hence $\vartheta$ is equal to a constant $\vartheta_0 > 0$.

Each doubling of the distance from the edge brings a new strip of the body into view, and all these strips contribute amounts of the same order to the reading at the edge (Figure 3(b)). To make this precise, let $a = a_{d-1}$ be the smallest of the scales that tend to infinity, and write $X = (X', X_{d-1})$. Fix an interior point $U_0{}'$ of the projection of $P$ to the first $d-2$ coordinates. Near this point the front edge of $\hat{P}_j$, where $U_{d-1}$ is largest, is the graph of a concave function $h_j$, and the rear edge is the graph of a convex function $h_j^-$. Both functions have a Lipschitz constant $N$ that does not depend on $j$, and $h_j(U_0{}') - h_j^-(U_0{}') \ge w_0 > 0$ for large $j$. In the original coordinates the front edge of $P_j$ is given by $X_{d-1} = a\,h_j(X_1/a_1, \ldots, X_{d-2}/a_{d-2})$, and since $a \le a_i$ its slopes are bounded by $N$ as well. Let $p_j \in K_j$ be a point over this edge whose first $d-2$ coordinates, divided by $a_1, \ldots, a_{d-2}$, are $U_0{}'$. As in the first case its normal has no vertical component. Since the supporting plane of $K_j$ at $p_j$ is unique, the edge is differentiable there. Its gradient $\sigma'$ satisfies $|\sigma'| \le N$, and the normal has the direction $(-\sigma', 1, 0)$.

Fix $c_1 > 0$ with $c_1(N+1) < ¼$. For every small $t > 0$ the projection $P_j$ contains, at the depth $at$ behind $p_j$ measured along $X_{d-1}$, a $(d-2)$-dimensional ball of radius $c_1at$. We describe its points in rescaled coordinates. For $z' \in \mathbb{R}^{d-2}$ with $|z'| \le c_1at$ let $U'$ be the point with the coordinates $U'_{0,i} + z'_i/a_i$, and let $U_{d-1} = h_j(U_0{}') - t$. Since $|U' - U_0{}'| \le c_1t$, the gap along $U_{d-1}$ from $U = (U', U_{d-1})$ to the front edge of $\hat{P}_j$ is between $¾t$ and $\frac{5}{4}t$, and the gap to the rear edge is at least $w_0 - \frac{5}{4}t$. Thus for a small fixed $t_0$ and each fixed $\zeta \in (0, t_0)$ all these points $U$ with $\zeta \le t \le t_0$ lie, for large $j$, in a compact subset of $P^\circ$ that does not depend on $j$. The lengths of the vertical fibers converge uniformly to $\vartheta_0$ there, and so for large $j$ the fiber of $K_j$ over each of the corresponding points $A_jU$ has length at least $½\vartheta_0$.

Let $q \in K_j$ be a point of one of these fibers. By the choice of $c_1$ the normal component of $p_j - q$ is at least $c\,at$, and $|p_j - q| \le C\,at$, because the vertical extent of $K_j$ is bounded while $a\zeta \to \infty$. Since the integrand of $I_j(p_j)$ is nonnegative on all of $K_j$, we may integrate over these points only and find

$$I_j(p_j) \ge c\,\vartheta_0 \int_\zeta^{t_0} (at)^{d-2}\,\frac{at}{(at)^d}\,a\,dt = c\,\vartheta_0 \log\frac{t_0}{\zeta},$$

where $c$ does not depend on $\zeta$. The left side tends to $\lambda$, while $\zeta$ can be arbitrarily small. This contradiction proves (2).

**Nearly independent endpoints.** The estimate (2) gives a quantitative form of Corollary 4. The total variation distance of two probability distributions $P$ and $Q$ is $\sup_A |P(A) - Q(A)|$. Given $\boldsymbol{X} = x$, the point $\boldsymbol{Y}$ has the distribution $P_x$ below.

***Corollary 8.*** *Let $K \subset \mathbb{R}^3$ be a convex body with $C^1$ boundary, and for $x \in \Sigma$ let $P_x$ be the distribution of the end of a ray that leaves $x$ in a direction chosen by the cosine law. Suppose that for every $x \in \Sigma$ the total variation distance between $P_x$ and the uniform distribution on $\Sigma$ is at most $\epsilon$. Then $\Delta/R_g \leq C\epsilon$ with $C$ universal.*

**Proof.** We scale $K$ so that its diameter is one. If the values of a function on $\Sigma$ lie in an interval of length $a$, its means with respect to the two distributions differ by at most $a\epsilon$. We use this for the two functions in the proof of Corollary 4, with $\Phi$ and $\gamma_3$ as defined there. The distances $|x - y|$ lie between zero and one, so $|m - \Phi| \leq \epsilon$ on $\Sigma$. The component of a unit vector in any direction lies between $-1$ and $1$, so $|\nabla\Phi - \gamma_3 \nu| \leq 2\epsilon$ on $\Sigma$, and the derivatives of $\Phi$ along $\Sigma$ are at most $2\epsilon$. A plane through two points of $\Sigma$ and an interior point of $K$ meets $K$ in a planar convex set of diameter at most one. Its perimeter is at most $\pi$, so the two points can be joined in $\Sigma$ by an arc of length at most $\pi/2$. Hence $\operatorname{osc}_\Sigma \Phi \leq \pi\epsilon$ and $\operatorname{osc}_\Sigma m \leq (\pi + 2)\epsilon$.

We also need a lower bound for $\ell$. If $x_1$ and $x_2$ are the ends of a diameter of $K$, then $\Phi(x_1) + \Phi(x_2) \geq |x_1 - x_2| = 1$, so $\Phi \geq ½ - \pi\epsilon$ on $\Sigma$ and $\ell \geq ½ - (\pi + 1)\epsilon$. We multiply by $\delta = \Delta/R_g \leq 1$ and use (2) in the form $\delta\ell \leq C(3) \operatorname{osc}_\Sigma m$. This gives $½\delta \leq \delta\ell + (\pi + 1)\epsilon \leq [(\pi + 2)C(3) + \pi + 1]\epsilon$. □

The linear order is optimal. Let $K$ be the image of the unit ball under the diagonal matrix $A$ with the entries $1 + h, 1, 1$ and small $h > 0$. For $x = Au$ and $y = Av$ with unit vectors $u \neq v$ we have $\nu_x \cdot (x - y) = |u - v|^2/(2|A^{-1}u|)$. The density of $P_x$ with respect to $dS_y$ is therefore $|u - v|^4/(4\pi\, |A^{-1}u|\, |A^{-1}v|\, |A(u - v)|^4) = \frac{1}{4\pi} + O(h)$, uniformly in $x$ and $y$. Since $S = 4\pi + O(h)$, the assumption of Corollary 8 holds with $\epsilon = O(h)$, while $\Delta/R_g = h/(1 + h)$.

## 10. The order of $C_*(\mu)$, and ellipses

To complete the proof of Theorem 2 we determine the order of $C_*(\mu)$. The lower bound comes from flat ellipsoids.

**The upper bound.** Let $V \geq \mu R_g^d$. Since $K$ lies in a ball of radius $R_g$, we have $S \leq \omega_d R_g^{d-1}$. By (1) we have $\ell \geq \mu R_g/b_d$, and (2) gives $\Delta \leq b_d C(d)\, \mu^{-1} \operatorname{osc}_\Sigma m$. So $C_*(\mu) \leq C\mu^{-1}$.

**The readings of an ellipsoid.** Let $K$ be the image of the unit ball under a diagonal matrix $A$ with positive entries $a_1, \ldots, a_d$. At the boundary point $x$ with the normal $n$ we have $A^{-2}x = n/|An|$. The end of the ray from $x$ in the direction $v$ satisfies $|A^{-1}(x + Lv)| = 1$, and for $p = -n \cdot v$ this gives $L = 2p/(|An|\, |A^{-1}v|^2)$. The integrand in the definition of $m$ is then even in $v$, so we can integrate over the whole sphere and divide by two. The mixed terms $v_i v_l$, $i \neq l$, vanish by symmetry, and we obtain

$$m = \frac{\sum_i n_i^2 J_i}{|An|}, \qquad J_i = \frac{1}{b_d} \int_{\mathbb{S}^{d-1}} \frac{v_i^2}{|A^{-1}v|^2}\, d\omega(v). \tag{25}$$

By the Cauchy-Schwarz inequality $\sum_i a_i\, n_i^2 \leq |An|$. Hence the largest reading is $\max_i J_i/a_i$, attained at the end of an axis.

**The lower bound.** Let the semiaxes be $(1, \ldots, 1, \epsilon)$ and put $k^2 = \epsilon^{-2} - 1$. Then $|A^{-1}v|^2 = 1 + k^2 v_d^2$, and hence $J_d \leq \omega_d/(b_d k^2)$. For $i < d$ we integrate first over the sections $v_d = t$ of the sphere. Since $\omega_{d-1} = (d - 1)b_d$, this gives

$$J_i = \int_{-1}^{1} \frac{(1 - t^2)^{(d-1)/2}}{1 + k^2 t^2}\, dt \leq \frac{\pi}{k}.$$

The largest reading is thus at most the larger of $\omega_d/(b_d k^2 \epsilon)$ and $\pi/k$. Both $1/(k^2\epsilon)$ and $1/k$ are equal to $\epsilon(1 + o(1))$ as $\epsilon \to 0$. Moreover $\pi < \omega_d/b_d$, because $\omega_d$ is $2\pi$ times the volume of the unit ball in $\mathbb{R}^{d-2}$, and $b_d$ is less than twice this volume. Hence

$$\operatorname{osc}_\Sigma m \leq \max_\Sigma m \leq \frac{\omega_d}{b_d}\, \epsilon\, (1 + o(1)),$$

while $R_g = 1$, $\Delta = 1 - \epsilon$ and $V = \omega_d \epsilon/d$. If we choose $\epsilon$ so that $V = \mu$, we obtain $\liminf_{\mu \downarrow 0} \mu\, C_*(\mu) \geq b_d/d$, and for $d = 3$ this bound is $\pi/3$. This completes the proof of Theorem 2.

**Ellipses.** By Section 7 the readings along a fixed smooth perturbation of the disk are constant to first order. For ellipses the first nonconstant term can be computed explicitly. Let the semiaxes be $1 \pm \epsilon$. In (25) we then have $J_i = \pi a_1 a_2 a_i/(a_1 + a_2)$ with $a_1 = 1 + \epsilon$ and $a_2 = 1 - \epsilon$, so that $m = (\pi/2)(1 - \epsilon^2) \sum_i a_i\, n_i^2/|An|$. The largest reading is therefore attained at the ends of both axes and the smallest one where $n_1^2 = (1 - \epsilon)/2$. With $\Delta = 2\epsilon$ we obtain

$$\operatorname{osc}_\Sigma m = \frac{\pi}{2}(1 - \epsilon^2)\left(1 - \sqrt{1 - \epsilon^2}\right) = \frac{\pi}{16}\Delta^2 + O(\Delta^4).$$

We do not know whether an estimate $\left(\Delta/R_g\right)^2 \leq C \operatorname{osc}_\Sigma m/\ell$ holds for all planar convex bodies close to a disk. Since $\ell \to \pi/2$ as $\epsilon \to 0$ for these ellipses, such an estimate would require $C \geq 8$.

# Acknowledgments

The question studied in this paper grew out of my work in room acoustics. The material has been in development for many years, and I thank my family for their patience over that time. I owe a lasting debt to my late mathematics teacher, Amos Matalon, who instilled in me a love of advanced mathematics at an early age, insisted that it be taken seriously, and set me on the path to research. He gave me much more than mathematics, and in many ways I owe him the life I have. Any remaining errors are my own.

# Declarations

**Use of AI tools.** The author posed the problem and developed all mathematical arguments and proofs in this paper. Large language models (OpenAI’s GPT and Anthropic’s Claude) were used as auxiliary tools to assist with bibliographic and prior-art searches, to perform independent mathematical and numerical consistency checks, in drafting and editing the exposition, and to help develop the plotting script for Figures 1–3. Figures 1–3 are deterministic geometric diagrams generated programmatically from explicit coordinates and formulas. No figure is AI-generated imagery. All mathematical statements, proofs, code, and text were verified by the author, who takes full responsibility for the content of the paper.

**Funding.** This research received no external funding. **Competing interests.** The author declares no competing interests. **Data availability.** This theoretical study uses no empirical datasets. The Python script for Figures 1–3 is available with the paper at https://doi.org/10.5281/zenodo.25334108. The proofs do not depend on the script or on the numerical checks.

# References

[1] B. Andrews, *Noncollapsing in mean-convex mean curvature flow*, Geom. Topol. **16** (2012), no. 3, 1413-1418.

[2] B. Andrews, M. Langford, and J. McCoy, *Non-collapsing in fully non-linear curvature flows*, Ann. Inst. H. Poincaré Anal. Non Linéaire **30** (2013), no. 1, 23-32.

[3] K. Bezdek, Z. Lángi, M. Naszódi, and P. Papez, *Ball-polyhedra*, Discrete Comput. Geom. **38** (2007), no. 2, 201-230.

[4] D. Bilyk, A. Chang, O. Heinävaara, R. W. Matzke, and S. Steinerberger, *A random line intersects $\mathbb{S}^2$ in two probabilistically independent locations*, J. Geom. Anal. **35** (2025), Paper No. 263.

[5] D. Bucur and I. Fragalà, *Rigidity for measurable sets*, Adv. Math. **414** (2023), Paper No. 108862.

[6] P. Cannarsa and C. Sinestrari, *Semiconcave functions, Hamilton-Jacobi equations, and optimal control*, Progress in Nonlinear Differential Equations and their Applications, vol. 58, Birkhäuser, Boston, 2004.

[7] G. Ciraolo and L. Vezzoni, *A sharp quantitative version of Alexandrov's theorem via the method of moving planes*, J. Eur. Math. Soc. **20** (2018), no. 2, 261-299.

[8] F. Comets, S. Popov, G. M. Schütz, and M. Vachkovskaia, *Billiards in a general domain with random reflections*, Arch. Ration. Mech. Anal. **191** (2009), no. 3, 497-537, Erratum: **193** (2009), no. 3, 737-738, doi:10.1007/s00205-009-0236-7.

[9] A. Figalli and Y. R.-Y. Zhang, *Sharp stability of Alexandrov's theorem for $C^1$ domains in the small-excess regime*, arXiv:2606.13335, 2026.

[10] M. Günther, *Über zwei spezielle inverse Probleme der Potentialtheorie*, Z. Anal. Anwend. **6** (1987), no. 5, 459-470.

[11] T. Hanyu, *Statistical foundations of revised reverberation theory for a diffuse sound field in a room*, arXiv:2610.21826, 2026.

[12] J. F. C. Kingman, *Mean free paths in a convex reflecting region*, J. Appl. Probab. **2** (1965), 162-168.

[13] B. R. Kloeckner and G. Kuperberg, *The Cartan-Hadamard conjecture and The Little Prince*, Rev. Mat. Iberoam. **35** (2019), no. 4, 1195-1258.

[14] Q. Li, W. Xie, and H. Yang, *Serrin's problem under Dirichlet perturbations: geometric compactness and sharp planar stability*, arXiv:2607.11812, 2026.

[15] A. S. Lotnikov, *Mean distance between points inside and on the boundary of a convex body*, Bachelor's thesis, arXiv:2608.14848, 2026.

[16] W. Reichel, *Characterization of balls by Riesz-potentials*, Ann. Mat. Pura Appl. (4) **188** (2009), no. 2, 235-245.

[17] L. A. Santaló, *Integral geometry and geometric probability*, second ed., Cambridge University Press, Cambridge, 2004.

[18] X.-W. Wang and Y. Su, *The optimal shape of an object for generating maximum gravity field at a given point in space*, Eur. J. Phys. **36** (2015), no. 5, 055010.

[19] W. W. Yuen and W. C. Tam, *Point mean beam length, a new concept to enhance the computational efficiency of multidimensional, non-gray radiative heat transfer*, Numer. Heat Transf. B **79** (2021), no. 3, 113-129.